\documentclass[11pt]{article}

\usepackage{times}
\usepackage{parskip}
\usepackage[margin=1in]{geometry}

\usepackage{float}
\usepackage{titlesec}
\titleformat{\subsubsection}[runin]
  {\normalfont\large\bfseries}{\thesubsubsection}{1em}{}

\usepackage[font={small,it}]{caption}
\usepackage{microtype} 
\usepackage[pdftex]{graphicx}
\usepackage{amssymb,amsthm,amsmath}

\usepackage{graphicx}
\usepackage{mathtools}
\usepackage{lscape}
\usepackage{subcaption}
\usepackage{suffix}
\usepackage{color}
\usepackage{setspace}
\usepackage{mathrsfs}
\usepackage[inline]{enumitem}
\usepackage{framed}
\usepackage{multirow}
\usepackage{wrapfig}
\usepackage[rflt]{floatflt}

\usepackage{qtree}

\RequirePackage[hyphens]{url}
\usepackage{xcolor}
\usepackage{hyperref}
\definecolor{darkblue}{rgb}{0.0,0.0,0.3}
\hypersetup{colorlinks,breaklinks,linkcolor=darkblue,urlcolor=darkblue,
            anchorcolor=darkblue,citecolor=darkblue}
\setlist*[enumerate]{label=(\roman*)}

\def\boxit#1{\vbox{\hrule\hbox{\vrule\kern6pt
          \vbox{\kern6pt#1\kern6pt}\kern6pt\vrule}\hrule}}
					
\usepackage{tikz}

\usepackage{nicefrac}
\usepackage{natbib}

\renewcommand{\det}{{\rm det}}

\newcommand{\ben}{\begin{enumerate}}
\newcommand{\een}{\end{enumerate}}
\newcommand{\beq}{\begin{equation}}
\newcommand{\eeq}{\end{equation}}
\newcommand{\bde}{\begin{description}}
\newcommand{\ede}{\end{description}}

\newtheoremstyle{slplain}
  {1\baselineskip\@plus.2\baselineskip\@minus.2\baselineskip}
  {.5\baselineskip\@plus.2\baselineskip\@minus.2\baselineskip}
  {\slshape}
  {}
  {\bfseries}
  {.}
  { }
  {}

\theoremstyle{slplain}

\newtheorem{theorem}{Theorem}

\newtheorem{lemma}[theorem]{Lemma}

\newtheorem{proposition}[theorem]{Proposition}
\newtheorem{remark}[theorem]{Remark}

\usepackage{booktabs,array}

\newcount\rowc

\graphicspath{{../../art/}{../art/}{./art/}{./}}

\allowdisplaybreaks

\title{A Random Projection Based Technique for Change Point Estimation in High Dimension
}
\author{Nilabja Guha \\The  University of Manchester \\ \\
Jyotishka Datta \\ Virginia Polytechnic Institute and State University}

\date{}

\usepackage{amsmath}
\usepackage{amsfonts}
\usepackage{amssymb}
\usepackage{graphicx}
\usepackage{algorithm}
\usepackage{algpseudocode}
\usepackage{mathrsfs}
\usepackage{caption}
\usepackage{subcaption}
\usepackage{pgffor}
\usepackage{amsthm}
\usepackage{placeins}
\usepackage{adjustbox}
\usepackage{enumerate}
\usepackage{color}

\begin{document}
\maketitle
\begin{abstract}We present a Bayesian framework for change point estimation in
high/ultra-high-dimensional observations, where the mean parameter changes
over time and the dimension $d$ may far exceed the number of
observations $n$. The key idea is to reduce the intractable
$d$-dimensional inference problem to a sequence of lower-dimensional
problems via random projections, exploiting the Johnson--Lindenstrauss
embedding to preserve pairwise distances up to a small multiplicative
factor. We establish consistency of change point selection and derive
convergence rates for the posterior under both known and unknown
covariance structure. 
The theoretical guarantees
hold in the high-dimensional regime where $d \gg n$, and the
methodology is illustrated through simulation studies on image data
 and functional data.
\end{abstract}

\section{Introduction}
We consider the following set up with high-dimensional observations where the mean structure changes over time. In particular, suppose we observe 
\begin{equation}
\underline{y}_1,\dots,\underline{y}_n \sim \mathcal{N}_d(\underline{\theta}_j,\Sigma_d), \quad \text{for} \quad i \in P_j, \underline{\theta}_j \in \mathbb{R}^d,
\end{equation} 
where $\mathcal{N}_d$ denotes the $d$-dimensional multivariate normal distribution, and $\{P_j\}$ is a partition of $\{1, \dots, n\}$, given by $P_j=\{i:nt_j< i \leq nt_{j+1}\}$ for  $j=0,\dots,l$. Here, $t_0=0< t_1\cdots<t_{l+1}=1$, are the locations of the change points, and the mean parameters satisfy: $\underline{\theta}_j,\neq \underline{\theta}_{j+1}$. High or ultra-high-dimensional parameter space, i.e. when ${\rm dim}(\underline{\theta}_j) \equiv d, \forall j$ is very large, such as tens or hundreds of thousand dimensional are routinely observed in many modern scientific applications such as neuroscience or genomics or geospatial analyses. For example, such situation arises when each observation is a pixelated single image and the dimension is the number of pixels, or each observation is a complex geometric object represented by large but finite number of discretization points, or change in stock volatility/return for various stocks in a  particular sector in an economic event. High frequency data in financial applications, where we observe return at fine time-grids, we observe high dimensional series which can be modeled as random functions and corresponding change point detection problem boils down to detecting change points in function valued variables.  In ultra-high-dimensional regime, a classical Bayesian change point analysis may become computationally prohibitive. For such class of high-dimensional change point estimation problems, the current literature is sparse and there is essentially no general methodology with established large sample properties,especially in a Bayesian framework. 

In the frequentist context, algorithms with explicit geometric interpretation can be found in  \citep{grundy2020high}, and testing-based techniques under sparsity were studied in \citep{wang2018high, enikeeva2019high}. Assuming the shift in mean structure is confined to a sparse subset of indices, \citet{wang2018high} find an optimal projection direction as the leading left singular vector of cumulative sum transformation matrix, and use univariate change point detection methods on the projected series. The hypothesis testing in \citet{enikeeva2019high} is based upon $\chi^2$-type test statistics: a linear statistics and a scan statistics based on maximums of projections over all subsets of a smaller dimension. \citet{enikeeva2019high} argues that the scan statistics is a preferred method in presence of sparsity and can detect changes of relatively lower magnitude. In \citet{grundy2020high} approach, changes in mean or covariance structure are detected by mapping the $d$-dimensional series to two dimensions, by considering the distances and angles between the data points and a reference point that change when the original points change in higher dimensions. For high-frequency financial  data, in econometrics application, testing based method has been explored for function valued variable in \citet{BONIECE2025106023}. 

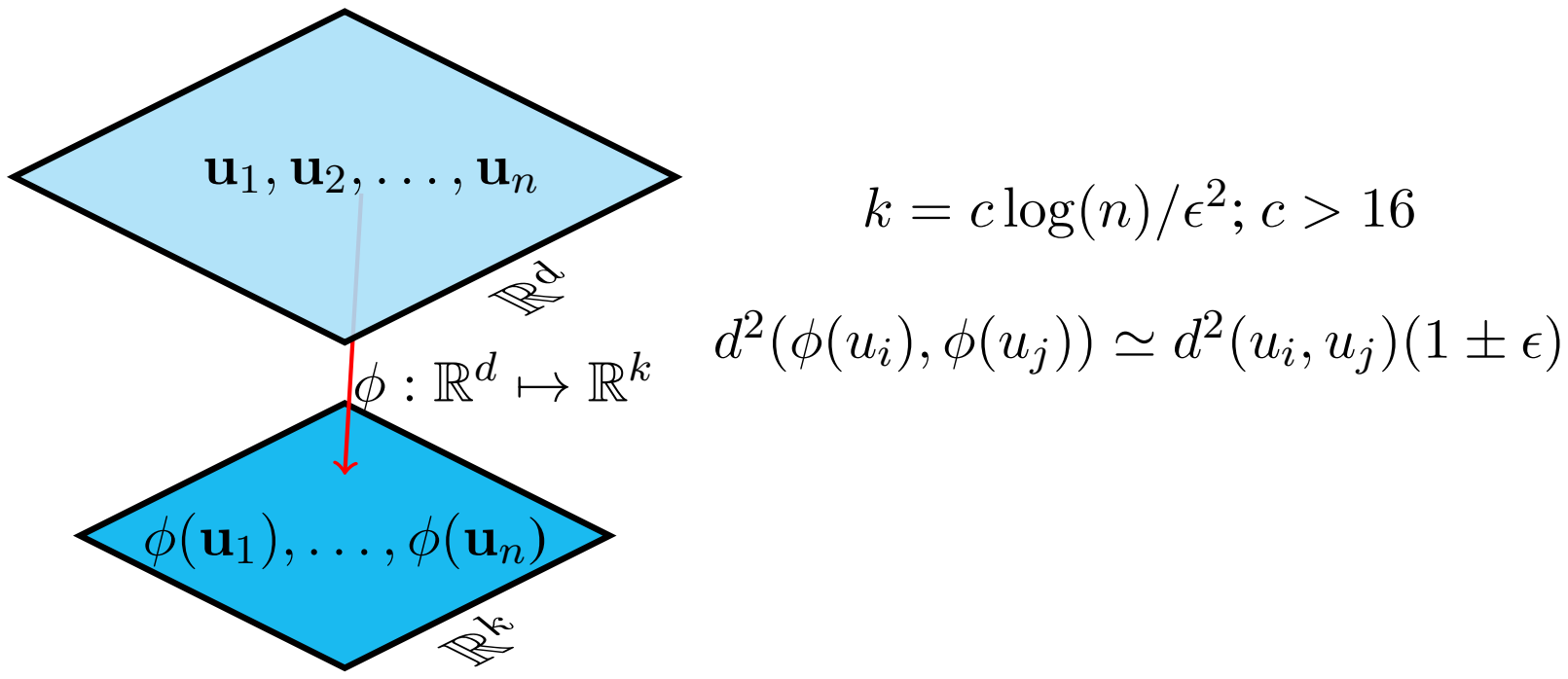
\begin{figure}
    \centering
\begin{tikzpicture}[scale=.9,every node/.style={minimum size=1cm}]
\tikzstyle{select arrow}=[->, thick,cyan!70!black]
\tikzstyle{action arrow}=[->, thick,cyan!90!black]
\tikzstyle{selected neuron}=[cyan!30]

   \begin{scope}[
    	yshift=-70,every node/.append style={
    	yslant=0.5,xslant=-1},yslant=0.5,xslant=-1
    	             ]
    	\fill[cyan!90,fill opacity=0.9] (0,0) rectangle (2,2);
    	\draw[black,very thick] (0,0) rectangle (2,2);
\node at (0.75,-0.3) {$\mathbb{R}^k$};
\end{scope}

\draw[action arrow, red] (0.125,1.125) -- (0,-1.0);

\begin{scope}[
            every node/.append style={
            yslant=0.5,xslant=-1},yslant=0.5,xslant=-1
            ]
        \fill[cyan!30,fill opacity=0.9] (0,0) rectangle (2.5,2.5);
        \draw[black,very thick] (0,0) rectangle (2.5,2.5);
\node at (1.125,-0.3) {$\mathbb{R}^d$};
\end{scope}

\node at (0.2,1.25) {$\mathbf{u}_1, \mathbf{u}_2, \ldots, \mathbf{u}_n$};
\node at (0,-1.5) {$\phi(\mathbf{u}_1), \ldots, \phi(\mathbf{u}_n$)};
\node at (1.2,-0.3) {$\phi: \mathbb{R}^d \mapsto \mathbb{R}^k$};
\node at (6,1) {$k = c \log(n)/\epsilon^2$; $c>16$};
\node at (6,0) {$d^2(\phi(u_i), \phi(u_j)) \simeq d^2(u_i, u_j)(1 \pm \epsilon)$};
\end{tikzpicture}
\caption{The Johnson-Lindenstrauss Lemma}
\label{fig:jl}
\end{figure}

To address such class of problems,  we  propose a fundamentally new Bayesian change point analysis based on lower dimensional embedding, based on the celebrated Johnson--Lindenstrauss embedding \citep{johnson1984extensions} (see Fig. \ref{fig:jl} for a visual representation). This work introduces \textbf{a novel random projection based  Bayesian technique} that has asymptotic guarantee and can be adapted in a wide variety of applications. The Johnson--Lindenstrauss embedding states that for a set of $n$ points of dimension $d$, there exists a projection: $\phi: \mathcal{R}^d \mapsto \mathcal{R}^k$ such that the pairwise distance is preserved up to a factor $\epsilon$, $0<\epsilon<2$. Choosing $k = c\frac{\log_e(n)}{\epsilon^2}$, choosing $c>0$ appropriately, for $\epsilon<0.5$, there exists at least one such projection $\phi$ such that for a set $\underline{u}_1,\cdots,\underline{u}_n$ in $d$ dimensional Euclidean space, $d^2_E(\underline{u}_i,\underline{u}_j)(1-\epsilon)\leq d^2_E(\phi(\underline{u}_i),\phi(\underline{u}_j))\leq d^2_E(\underline{u}_i,\underline{u}_j)(1+\epsilon)$ with $d_E$ being the standard norm in the Euclidean space. Consequently, similar results hold for inner products.  Extensions for general geometric structure is possible and have been studied extensively in the field of computational geometry \citep{baraniuk2009random, dasgupta2008random, clarkson2008tighter}. 

The proposed approach offers several contributions relative to the existing literature. First, unlike the frequentist projection methods of \citet{wang2018high} and \citet{enikeeva2019high}, which rely on a single optimal or $\chi^2$-based projection, our method uses multiple independent random projections and combines the resulting posterior evidence, providing robustness against any single projection's failure. Unlike \citet{grundy2020high}, which maps to a fixed two-dimensional space, the embedding dimension $k_n$ here grows with $n$ in a controlled manner, and the resulting procedure carries formal Bayesian posterior consistency guarantees. We provide theoretical results under both known and unknown covariance structure. Moreover, the Bayesian approach accounts for uncertainty in the change-point locations.

The structure of this paper is as follows. In Section \ref{sec:randproj}, we describe the random projection model and the Bayesian hierarchical prior. In Section \ref{sec:largesample}, we state the large-sample consistency results and convergence  rates. 
In section \ref{sec:combine}, we comment on combining random projections.
In Section \ref{sec:sampling}, we describe the sampling scheme for posterior sampling. In Section \ref{sec:numerical}, we present simulation studies, and in Section \ref{sec:conclusion} we offer concluding remarks.

\section{Random projection and  change point model}\label{sec:randproj}

For $d_n$ dimensional observations, $\underline{y}_1,\dots,\underline{y}_n$, $n_{pr}$ many random projection matrices $\frac{1}{\sqrt{k}}A_1,\dots,\frac{1}{\sqrt{k}}A_{n_{pr}} $  are selected, corresponding to the projections $\phi_1,\dots,\phi_{n_{pr}}$ with appropriately chosen $k$ such that all pairwise distances are preserved up to a small $\epsilon>0$ factor with high probability. Consider a total of $l$ many change points under the true model,  and the $l+1$ many corresponding partitions $P_j;j=1,\dots,l;$ with their mean being $\underline{\theta}_j$'s after embedding the observation $k \ll d$ dimension, $\phi_m(\underline{\theta}_j)=\theta^{\phi_m}_j$ be the corresponding mean and variance covariance matrix for each observation given $\phi_m(\cdot)$ is given by $\Sigma_{\phi_m}=\frac{1}{k}A\Sigma A'$. If $d(\underline{\theta}_i,\underline{\theta}_j) \geq \Delta_n$ for all $i\neq j$, then intuitively, the change points in means should remain projection invariant with high probability for a small $\epsilon$.  In particular, we have the following model,
 \begin{eqnarray}
 \underline{y}_i\sim MVN(\underline{\theta}_j,\Sigma_d), i \in P_j, P_j=\{i:nt_j< i \leq nt_{j+1}\}, j=0,\cdots,l; \underline{\theta}_j\neq \underline{\theta}_{j+1}.
 \label{model1}
  \end{eqnarray}
Under the above setup, we  first state the proposition addressing the change point problem for the lower dimensional embedding. Although, this result follows using standard tool found in literature and is well-studied,  for sake of completeness, we state it separately.

\begin{proposition}
Under the set up of equation  \ref{model1}, for $d=d_n$,  choosing $\phi$ to be $\frac{1}{\sqrt{k}}A_{k\times d}$ a matrix with entries as independent standard normal variates and scaled by $k=k_n$ with $c\frac{\log (n)}{\epsilon_n^2}; c>16$, the pairwise distances between $\underline{\theta}_j$  would be preserved up to a factor of $(1+\epsilon_n)$ with  probability $1-\alpha_n$, when $n,d_n \to \infty$, and $\epsilon_n, \alpha_n\rightarrow 0$. 
\label{prop1}
\end{proposition}

\begin{proof}
For any two  $\underline{\theta}_l$ and $\underline{\theta}_m$, using $\chi^2$ tail bounds, for $l\neq m$, 
\[P\Large(\|\underline{\theta}_l-\underline{\theta}_m\|_2^2(1-\epsilon_n)\leq \|\frac{1}{\sqrt{k}}A_{k\times d}(\underline{\theta}_l-\underline{\theta}_m)\|^2\leq \|\underline{\theta}_l-\underline{\theta}_m\|_2^2(1+\epsilon_n),  \forall l,m \Large)\geq 1-2{n\choose 2} e^{-k_n\frac{\epsilon_n^2}{8}} \]
for $\epsilon_n<1/2$. Hence, choosing  $k_n=c\frac{\log (n)}{\epsilon_n^2}; c>16$, $ 2{n\choose 2} e^{-k_n\frac{\epsilon_n^2}{8}}\rightarrow 0$ as $n\uparrow \infty$ and the result follows. 

\end{proof}

\vspace{-.15in}
\subsection{Model and prior}
Next, we write down the prior and the complete hierarchical model for the projected data. Let $I_i$ be the indicator function for $i$ th observation point being a change point. Hence,$\sum_iI_i$ is the number of change points, and $\sum_iI_i+1$ is the number of partitions. Here, we are interested in the posterior distribution of $I_i$'s given the observed data. Using independent  Bernoulli prior with small success probability \citep{guha2021posterior}, we penalize the number of segments/change points. Here, the  prior adaptively changes with $n$, the number of observations, and the and the embedding dimension.

The complete hierarchical model and prior can be written as follows:
\begin{eqnarray}
 & I_i\sim Bernoulli(p_n),\sum_iI_i=l;\nonumber\\
& \phi_m(\underline{y}_i)\sim  MVN(\underline{\theta}^{\phi_m}_j,\Sigma_{\phi_m}); i\in P_j,j=1,\dots,l+1.\\
 &\underline{\theta}^{\phi_m}\sim \pi(\underline{\theta}^{\phi_m}).
 \label{rdproj_prior}
 \end{eqnarray}

 Given the projection operator, we can marginalize over marginalizing over $\theta^{\phi_m}_j$, a posterior sampling algorithm (discussed later) is developed to sample change point configurations given data.
Based on the posterior samples of $I_i$'s the posterior of probability of can be estimated by its Monte Carlo estimate. A point is characterized as change point if the posterior probability of corresponding indicator is more than a prefixed threshold, say $0.5$. 
\vspace{-.15in}
\subsubsection{Combining the projection operators}
Choosing the embedding space dimension suitably,  with high probability all pairwise distance are preserved up to a small $\epsilon$ factor.  Under the current set up, if change points  are projection invariant with high probability, then a large proportion of the random projection should identify the change points. Assuming, all such projection choices are equally likely, posterior probability of a projection can be found by computing the marginal probability of the selected  model under each  projection, under uniform prior on the space of projection operators. 

Let $n_{pr}$ be the number of projection matrices used.  For $m$-th projection matrix, we write the indicator functions $I_i^m$ corresponding to the change point locations. Let ${\bf Z}^m_n=\phi_m({\bf Y}_n)$. We can write down the following sampling algorithm. Note that, ${z}_i^m\sim N(\frac{1}{\sqrt{k}}A_m\underline{\theta}_j,\Sigma_m)$, for $i \in P_j$, where $\frac{1}{\sqrt{k}}A_m$ is the projection matrix corresponding to $\phi_m$, $\Sigma_m=\frac{1}{k}A_m \Sigma A_m'$.

Next, we write down the algorithm for Bayesian estimation of change point, for fixed and known covariance matrix.
\begin{itemize}
\item For $m=1,\cdots, n_{pr}$. Compute $A_m,\Sigma_m$, $z^m_i$'s for $i=1,\dots,n$.
\item Compute the estimator of $P(I_i^m|{\bf Z}^m_n)$, namely $\widehat{P(I_i^m|{\bf Z}^m_n)}$ from MCMC.
\item Then we compute \[\widehat{P(I_i|\cdot)}=(n_{pr})^{-1}\sum_{m=1}^{n_{pr}}\widehat{P(I_i^m|{\bf Z}^m_n)}.\]
\end{itemize}

\begin{remark}
Note that here we specifically focus on Bayesian change point estimation in high dimension and later prove consistency of such techniques in next section. However, similar method can be applied for frequentist techniques suited for multivariate observations, that is we can compute change point for lower dimension, and further inference can be drawn over the empirical distribution of change point locations based on repeated independent random projection. 
\end{remark}
\begin{remark}
Later we show that change points will detected with high probability around a small neighborhoods true change points and  we will select the correct number of change points with high probability. Based on Theorems presented in Section \ref{sec:largesample}, we detect change points in a small interval around the true locations over random projections (Section 4).

\end{remark}

\vspace{-.15in}
\section{Large sample properties}\label{sec:largesample}
We assume that $t^*_0=0<t^*_1<\cdots<t^*_{l^*}<1=t^*_{l^*+1}$ be the location of true change points and $P^*_j;j=1,\cdots,l^*$ be the true partitions corresponding to the true change points, where $P_j^*$ contains indices corresponding observations $Y_i$ for $nt^*_{j-1}<i\leq nt^*_{j+1}$ for $j\in \{1\dots,l^*\}$. Let ${\underline{\tau}^*}^{(l^*)}$ denote the set of true change points, and  $M_{{\underline{\tau}^*}^{(l^*)},l^*}$ be the model corresponding to true change point  combination and slightly simplifying the notation will be denoted later by $M_{{\underline{\tau}^*},l^*}$ .  Let Let ${\underline{\tau}}^{(l)}$ correspond to change point combination $t_0=0<\tilde{t}_1<\cdots\tilde{t}_l<1=t_{l+1}$, and $M_{{\underline{\tau}}^{(l)},l}$ or $M_{{\underline{\tau}},l}$ be the corresponding model. Also, $P_j$ be the $j$ the partition of the indices corresponding to $t_{j-1}$ and $t_j$ for $\underline{\tau}^{(l)}$. We have $\underline{\theta}_j^*$ as the true mean vector for $i$ th observation  for  $i\in P_j^*$. 

 Let ${\bf Y}_n$ be the $n\times d_n$ observation matrix, where $i$ th row corresponds to $i$ th observations, let $P({\bf Z}^\phi_n|M_{{\underline{\tau}},l})$ be  the marginal likelihood of ${\bf Z}^\phi_n=\phi({\bf Y}_n)$( that is marginalizing over the mean parameter), and $P({\bf Z}^\phi_n|M_{{\underline{\tau}^*},l^*})$ is the likelihood for the model with true change point configuration. Let $BF(M_{t^*,l^*},M_{\tilde {t},l})$ denote the Bayes factor between the corresponding  models. 
 
  For a typical projection operator $\phi$,  $z^\phi_i$ denotes the $k$ length observation vector, and ${z}^\phi_i\sim N(\frac{1}{\sqrt{k_n}}A\underline{\theta}^*_j,\Sigma_\phi)$ for $i\in P_j^*$, where $\Sigma_\phi=\frac{1}{k_n}A\Sigma A'$. For convenience, we drop the $\phi$ index and denote them as $z_i$'s.  First we note some results on the eigenvalues for  the global covariance matrix for the lower dimensional embedding induced by the operator $\phi$ (or equivalently by the matrix $A$). 
 Singular values of tall-rectangular matrices  have been studied extensively in literature, especially in the context of compressed sensing. For a $k_n\times d_n$ matrix $B$ where the entries  mean zero i.i.d random variables  , and where $k_n/d_n\rightarrow  \lambda\in (0,1)$, then under some moment conditions the largest and smallest singular values $s_1(B)$ and $s_{k_n}(B)$ can be bounded. In particular  $\frac{1}{\sqrt{d_n}}s_1(B)\sim 1+\sqrt{\lambda}$, and  $\frac{1}{\sqrt{d_n}}s_{k_n}(B)\sim 1-\sqrt{\lambda}$ \citep{silverstein1985smallest}. For $k_n/d_n\rightarrow 0$, we have $P(s_{k_n}(B)>c\sqrt{d_n})\geq 1-e^{-c{d_n}}$ for some constant $c>0$ (see \citet{rudelson2009smallest}).  Imposing fairly simple conditions on the Eigen values of the  $\Sigma$, we can state the following result.

We assume the following. 

{\bf Assumption C} The  Eigen values of $\Sigma$ are bounded away from zero and infinity.

Then we can state the following result.

\begin{proposition}
Suppose, assumption {\bf C} holds.  Then \[P (c_1\frac{d_n}{k_n}<\lambda_{k_m}(\Sigma_\phi)\leq  \lambda_1(\Sigma_\phi)<c_2 \frac{d_n}{k_n})\geq 1-e^{-c_0d_n}\] 
where $c_0,c_1,c_2$ are positive constants and  $\lambda_1(\Sigma_\phi), \lambda_{k_n}(\Sigma_\phi) $ are the largest and smallest Eigen values of $\Sigma_\phi$, respectively.
\label{eigen_prop}
\end{proposition}

To establish Bayes factor consistency and general posterior consistency, the form of marginal likelihood $P({\bf Z}^\phi_n|M_{{\underline{\tau}},l})$ for a change point combination denoted by $\underline{\tau}^{(l)}$ is given next under the set up described in equation \eqref{rdproj_prior}, for a particular projection operator $\phi$. The result is derived by marginalizing the mean parameter  $\underline{\theta}^{\phi}$ and summarized in the following lemma. Let $\underline{\bar{z}}^{(j)}$ the average of $\underline{z}_i$'s for $i$ in $P_j$. Let ${\mathscr{S}}^\phi_j=\sum_{i\in P_j}(\underline{z}_i-\underline{\bar{z}}^{(j)})(\underline{z}_i-\underline{\bar{z}}^{(j)})'$, and $n_j$ be the number of observations in $P_j$, for $j=1,\dots, l+1$ for the induced $l+1$ partitions of $[0,1]$ corresponding to $\underline{\tau}^{(l)}$.

\begin{lemma}
Under the set up of equation \eqref{rdproj_prior}, for a projection operator $\phi$, and the corresponding projection matrix $A$, and for flat normal priors on $\underline{\theta}^\phi_j$'s
\begin{eqnarray}
-2\log P({\bf Z}^\phi_n|M_{{\underline{\tau}},l})=\sum_{j=1}^{l+1} tr(\Sigma_\phi^{-1}{\mathscr{S}}^\phi_j)+\sum_{j=1}^{l+1}\large(\log det (n_j\Sigma_\phi^{-1})-k_n\log 2\pi\large)+n\log det (\Sigma_\phi)+C\nonumber\\
\label{eq_marg}
\end{eqnarray}
where $C$ is constant over  change point configurations.
\label{lem_marg}
\end{lemma}

Using the above form in Lemma \ref{lem_marg} and suitable prior choice for the change point at $i$ th location we show the consistency. Denoting the  minimum $l^2$ norm square distance between consecutive true mean parameters by $\Delta_n$, the consistency depends on the relationship between $d_n$, $n$, $k_n$ and $\Delta_n$.  

Using normal prior with mean zero and finite variance gives rise  to equation similar to \ref{eq_marg} that differs only in the order of $k_n$, and results derived here will hold for it as well. 
\subsection{Change point selection consistency and convergence rate for  known $\Sigma$}

In this subsection, we state the main results for known $\Sigma$ case. For two positive sequences $\{a_n\}_{n\geq 1},\{b_n\}_{n\geq 1}$, $a_n\prec b_n$ implies $a_n/b_n\rightarrow 0$, as $n\uparrow \infty$, and $a_n\preceq b_n$ implies that $a_n$ less than a constant multiple of $b_n$ for large $n$.
We assume the following.

{\bf Assumption A}

\begin{itemize}
\item[A1] $\max_j\{\|\underline{\theta}^*_j\|_\infty \}<\infty$, $\tau^*_{j+1}-\tau^*_{j}\geq \delta_n$.
\item[A2] $min_{i}\|\underline{\theta}^*_i-\underline{\theta}^*_{i+1}\|_2^2=\Delta_n$, and $n\frac{\sqrt{k_n}\delta_n\Delta_n}{d_n}\succ {\sqrt{n} } \sqrt{\log n}$  and $n\delta_nk_n\frac{\Delta_n}{d_n}\succ -\log p_n$.


\item[A3] $k=k_n=c\frac{\log (n)}{\epsilon^2}$ with $; c>16$, where $\epsilon<1/2$.

\end{itemize}

For prior $Bernoulli(p_n)$ for $I_i$'s we assume:

{\bf Assumption P} $ -\log p_n\succ \max\{k_n \log n,\frac{d_n}{\Delta_n} \log n\}$.

Let $0<\tilde{t}_1<\dots<\tilde{t}_l<1$  be a change point combination denoted by $\tilde{\underline{\tau}}^{(l)}$, and  $M_{\tilde {\underline{\tau}},l}$ be the corresponding model. For a projection operator $\phi$, $\Pi(M_{\tilde {\underline{\tau}},l}|{\bf Y}_n,\phi)$ be the posterior probability of the model given the data and random projection matrix $A=A^\phi$. $\Pi_\phi(M_{\tilde {\underline{\tau}},l}: M_{ {\underline{\tau}}^*,l^*})$ be the ratio of posterior probabilities between two models with proposed change point and true change points.

 We show convergence result terms of Hausdorff metric $d_H$ between two change point configurations given by $d_H( {\underline{\tau}}^*, \tilde{\underline{\tau}}^{(l)})=\max\{d_1( {\underline{\tau}}^*, \tilde{\underline{\tau}}^{(l)}),d_2( {\underline{\tau}}^*, \tilde{\underline{\tau}}^{(l)})\}$. Here,   $d_1( {\underline{\tau}}^*, \tilde{\underline{\tau}}^{(l)})=\max_{j \in \{1\dots l^*\}}min_{k\in\{1,\dots,l\}}|t^*_j-\tilde{t}_k|$, and $d_2( {\underline{\tau}}^*, \tilde{\underline{\tau}}^{(l)})=d_1(  \tilde{\underline{\tau}}^{(l)},{\underline{\tau}}^*)=\max_{k \in \{1\dots l\}}min_{j\in\{1,\dots,l^*\}}|t^*_j-\tilde{t}_k|$.

 {\bf Assumption R}
For a sequence,  $\xi_n\geq 0, \xi_n\rightarrow 0$ as $n\uparrow \infty$ assume:\\
\begin{itemize}
 \item[]$\sqrt{n\xi_n}\sqrt{k_n} \frac{\Delta_n}{d_n}\succ \sqrt{\log n}$; $\sqrt{n}\sqrt{k_n}  \frac{\delta_n\Delta_n}{d_n}\succ \sqrt{\log n}$; and  $n\xi_nk_n\Delta_n/d_n\succ \max\{1,-\log p_n,k_n\log n\}$.
\end{itemize}

Using the assumptions stated above the the following results can be stated. First we state a result Bayes factor consistency under the metric $d_1$.
\begin{theorem}
Under the set up of equation \eqref{model1} and prior given in equation \ref{rdproj_prior}, under assumptions {\bf A}, {\bf C}, {\bf R},  \[BF(M_{\tilde {\underline{\tau}},l}: M_{ {\underline{\tau}}^*,l^*})\rightarrow 0 \text { in probability  } \]
if  $d_1( {\underline{\tau}}^*, \tilde{\underline{\tau}}^{(l)})\succeq \xi_n.$
\label{thm_rate0}
\end{theorem}
\begin{theorem}
Under the set up of equation \eqref{model1} and prior given in equation \ref{rdproj_prior}, under assumptions {\bf A}, {\bf C}, {\bf P}, {\bf R},  \[\Pi_\phi(M_{\tilde {\underline{\tau}},l}: M_{ {\underline{\tau}}^*,l^*})\rightarrow 0 \text { in probability  } \]
if $ l\neq l^*$; 
and \[\Pi_\phi(M_{\tilde {\underline{\tau}},l}: M_{ {\underline{\tau}}^*,l^*})\rightarrow 0 \text { in probability }\]
if  $d_H( {\underline{\tau}}^*, \tilde{\underline{\tau}}^{(l)})\succeq \xi_n, l= l^*$.
\label{thm_rate}
\end{theorem}

\begin{remark}
Note that in Theorem \ref{thm_rate0}, and \ref{thm_rate} the lower dimensional projection ${\bf Z}_n$ is random and the these Theorems signify that the convergence of the  Monte-Carlo estimator   averaged over random projections. In particular we consider projection operators $\phi_1,\dots,\phi_{n_{pr}}$, and for $\phi_m$ for $m\in \{1,\dots,n_{pr}\}$, we have  lower dimensional projected observations ${\bf Z}^{\phi_m}_n$ and the probability of change point at $i$ th observation is estimated by ${n_{pr}}^{-1}\sum_{m=1}^{n_{pr}}\Pi_{\phi_m}(I^m_i=1|{\bf Z}^{\phi_m}_n)$.
\label{thm_discussion}
\end{remark}
\begin{remark}{\bf Comments on the assumption}
From equation \ref{eq_marg} the part corresponding to $P_j$ can be decomposed as the following,
\begin{eqnarray}
tr(\Sigma_\phi^{-1}{\mathscr{S}}^\phi_j)=\sum_{i\in P_j}(\underline{z}_i-\underline{\bar{z}}^{(j)})'\Sigma_\phi^{-1}(\underline{z}_i-\underline{\bar{z}}^{(j)})=S_{1j}+S_{2j}+S_{3j}+E_{1j}+E_{2j}+E_{3j}\nonumber\\
\label{decomp}
\end{eqnarray}
where $S_{1j}=\sum_{i\in P_j}(\underline{z}_i-{\theta^*}^{\phi}_i)'\Sigma_\phi^{-1}(\underline{z}_i-{\theta^*}^{\phi}_i)$; $S_{2j}=\sum_{i\in P_j}({\theta^*}^{\phi}_i-E[\underline{\bar{z}}^{(j)}])'\Sigma_\phi^{-1}({\theta^*}^{\phi}_i-E[\underline{\bar{z}}^{(j)}])$; $S_{3j}=\sum_{i\in P_j}(E[\underline{\bar{z}}^{(j)}]-\underline{\bar{z}}^{(j)})'\Sigma_\phi^{-1}(E[\underline{\bar{z}}^{(j)}]-\underline{\bar{z}}^{(j)})$; and $E_{1j}$, $E_{2j}$,$E_{3j}$ are the corresponding cross-product terms. The assumptions guarantee that the bias term $S_{2,j}$ dominates the cross-product terms for a alternative model, and the prior on indicators ensures that we do not sub-partition the true segments/partitions.

\label{proof_sketch}
\end{remark}
\begin{remark}
{\bf Comment on rate:} For $d_n\sim n^{\alpha}$ and $\Delta_n\sim n^\beta$, we have ${k_n}{\xi_n}\succ  n^{2(\alpha-\beta)-1} \log n$, and hence, for $\alpha>\beta$, the lower bound of the order of $\epsilon_n$ is given by $\xi_n\succ k_n^{-1} n^{-1+\Delta'}\log n$ and $\xi_n\succ n^{-1+\frac{\Delta'}{2}}\log n$ with $\Delta'=2(\alpha-\beta)$.

\label{minmax_rate}
\end{remark}

\subsection{Unknown $\Sigma$}
Till now, it has been assumed that the $d_n\times d_n$ covariance matrix $\Sigma$ is known, and as a result the $k_n\times k_n$ covariance matrix for the projection ${\bf Z}_n^\phi$, $\Sigma_\phi$ is known. However that may not be the case, and for unknown covariance structure an empirical Bayes type estimator is established.

\subsubsection{An empirical estimator of $\Sigma$.}
We estimate $\Sigma_\phi$ by $\widehat{\Sigma}_\phi(\underline{\tau}^{(l)})$ for given change point configuration $\underline{\tau}^{(l)}$ with $l$ change points (i.e. $l+1$ resulting partition for normalized time). In particular, we have 
 \begin{eqnarray}
 \hat{\Sigma}_\phi=\widehat{\Sigma}_\phi(\underline{\tau}^{(l)})=n^{-1}\sum_{j=1}^{l+1}\sum_{i\in P_j}(\underline{z}_i-\underline{\bar{z}}^{(j)})(\underline{z}_i-\underline{\bar{z}}^{(j)})'=n^{-1}\sum_{j=1}^{l+1}\mathscr{S}_j^\phi(\underline{\tau}^{(l)}).\nonumber\\
 \label{emp_sig}
 \end{eqnarray}
 
 From equation \eqref{eq_marg} for the empirical  we can write the following comparing the log-marginals of true and alternate change point configuration. For $\widehat{P({\bf Z}^\phi_n|M_{{\underline{\tau}},l})}$, and $\widehat{P({\bf Z}^\phi_n|M_{{\underline{\tau}}^*,l^*})}$ the marginal probability under a generic configuration ${\underline{\tau}}^{(l)}$ and true configuration ${\underline{\tau}^*}^{(l^*)}$, where $\widehat{P({\bf Z}^\phi_n|\dots)}$ implies the marginal evaluated at the empirical estimate i.e. at  the MLE in this case:
  \begin{eqnarray}
  -2\log \widehat{P({\bf Z}^\phi_n|M_{{\underline{\tau}},l})}+ 2\log \widehat{P({\bf Z}^\phi_n|M_{{\underline{\tau}}^*,l^*})}=-(n-1-l^*)\log det  (\widehat{\Sigma_\phi}({\underline{\tau}^*}^{(l^*)}))+(n-1-l)\log det  (\widehat{\Sigma_\phi}(\underline{\tau}^{(l)}))\nonumber\\
  +k_n\sum_{j}\log n_j-k_n\sum_{j}\log n^*_{j}+C_n,
 \label{emp_marg_diff}
 \end{eqnarray}
where $|C_n|\preceq k_n$.

Showing consistency under this empirical estimate from \eqref{emp_sig}  involves replacing $\hat{\Sigma}_\phi({\underline{\tau}^*}^{(l^*)})$ by $\Sigma_\phi$, and controlling the approximation error.  Let $\hat{\Sigma}_{\phi,s}^*=\widehat{\Sigma^*_{\phi,s}}({\underline{\tau}^*}^{(l^*)})$ be the scaled version of $\hat{\Sigma}_\phi^*=\widehat{\Sigma_\phi}({\underline{\tau}^*}^{(l^*)})$, with  $\underline{\bar{z}}^{(j)}$ related by the true means $\underline{\theta}_i^{*,\phi}$. For convenience, drop the argument ${\underline{\tau}^*}^{(l^*)}$.

We will require some tools from matrix perturbation theory and detailed in the appendix section. To this end we state the following result regarding approximation of $\tilde{\Sigma}^*_{\phi,s}=\frac{k_n}{d_n}\frac{1}{n}\sum_{j}\sum_{i\in P^*_j}(\underline{z}_i-\underline{\theta}_i^{*,\phi})(\underline{z}_i-\underline{\theta}_i^{*,\phi})'$. 

\begin{proposition}
For the empirical estimate given in \eqref{emp_sig} we have for some constant $c^*>0$
 \begin{eqnarray}
 P(\|\tilde{\Sigma}^*_{\phi,s}-\frac{k_n}{d_n}\Sigma_\phi\|_\infty>\epsilon_n)\leq e^{-nc^*\epsilon_n^2},
 \label{emp_error_eq}
 \end{eqnarray}
\label{emp_error_prop}
where $\|\cdot\|_\infty$ denotes entry-wise sup-norm.
\end{proposition}

\begin{remark}
For unknown $\Sigma$,  for a projection operator $\phi$, we use the log- marginal difference from equation \eqref{emp_marg_diff} to evaluate $P(I_i^\phi|\cdot)$ in Metropolis-Hastings step. 
\label{mcmc_emp}
\end{remark}

%

For unknown $\Sigma$ we will require additional conditions as the following.

{\bf Assumption R:2}
\begin{itemize}
\item[i.] $k_n^7{\log n}\prec {n}$.
\end{itemize}


We can now state the following rate related theorem for Bayes factor consistency for empirical estimate.

\begin{theorem}
Assume Model in equation \eqref{model1} and prior in \eqref{rdproj_prior}. Then for unknown fixed $\Sigma$, for the empirical estimator  $\hat{\Sigma}_\phi(\underline{\tau}^{(l)})$  of $\Sigma_\phi$, under the set up of Theorem \ref{thm_rate0}, under assumptions {\bf A}, {\bf C}, {\bf R, R2}, \[BF(M_{\tilde {\underline{\tau}},l}: M_{ {\underline{\tau}}^*,l^*})\rightarrow 0 \text { in probability  } \]
if  $d_1( {\underline{\tau}}^{*,l^*}, \tilde{\underline{\tau}}^{(l)})\succeq \xi_n.$
\label{emp_bf}
\end{theorem}

\begin{theorem}
Assume Model in equation \eqref{model1} and prior in \eqref{rdproj_prior}. Then for unknown fixed $\Sigma$, for the empirical estimator  $\hat{\Sigma}_\phi(\underline{\tau}^{(l)})$  of $\Sigma_\phi$, under the set up of Theorem \ref{thm_rate}, under assumptions {\bf A}, {\bf C}, {\bf R, R2}, {\bf P} \[\Pi_\phi(M_{\tilde {\underline{\tau}},l}: M_{ {\underline{\tau}}^*,l^*})\rightarrow 0 \text { in probability  } \]
if $ l\neq l^*$; 
and \[\Pi_\phi(M_{\tilde {\underline{\tau}},l}: M_{ {\underline{\tau}}^*,l^*})\rightarrow 0 \text { in probability }\]
if  $d_H( {\underline{\tau}}^{*,l^*}, \tilde{\underline{\tau}}^{(l)})\succeq \xi_n, l= l^*$.
\label{emp_main}
\end{theorem}

\begin{remark}
{\bf Consistency under  misspecification.} While we assume a normal likelihood in \eqref{model1}, Theorems \ref{thm_rate0}, \ref{thm_rate}, \ref{emp_bf} and \ref{emp_main}, the result holds if we assume sub-Gaussian tail on the error, and the posterior is computed under misspecified Gaussian likelihood.  Asymptotic order of various components of equations \eqref{decomp} and \eqref{emp_marg_diff} will remain unchanged and the our main results hold.
\label{misspec}
\end{remark}
\subsubsection{Prior on $\Sigma$.}
Using improper prior on the space of positive definite matrices, $\Pi (\Sigma^{-1}_\phi) \propto 1$ and marginalizing $\Sigma_\phi$ essentially boils down to equation \eqref{emp_sig} and additional terms  which increase slowly with $n$, and the results from Theorems \ref{emp_bf} and \ref{emp_main} will follow.

In particular, under $\Pi (\Sigma^{-1}_\phi) \propto 1$,  we have 
  \begin{eqnarray}
  -2\log {P({\bf Z}^\phi_n|M_{{\underline{\tau}},l})}+ 2\log {P({\bf Z}^\phi_n|M_{{\underline{\tau}}^*,l^*})}=-(n+k_n-l^*)\log det  (\widehat{\Sigma_\phi}({\underline{\tau}^*}^{(l^*)}))+(n+k_n-l)\log det  (\widehat{\Sigma_\phi}(\underline{\tau}^{(l)}))\nonumber\\
  +k_n\sum_{j}\log n_j-k_n\sum_{j}\log n^*_{j}+R_n
 \label{emp_marg_diff_prior}
 \end{eqnarray}
 with $|R_n|\preceq O_p(k_n\log n)$. Analogous expression can be derived for Wishart prior  on the $\Sigma_\phi^{-1}$, and   Theorems \ref{emp_bf} and \ref{emp_main} will hold.

\section{Combining the random projections}\label{sec:combine}
It should be noted that  we select correct number of change points with high probability (approaching one as $n$ the number of observation goes to infinity), and select change points within $\xi_n$ length neighborhood of true change points with probability approaching one as $n\uparrow \infty$, where $\xi_n$ is given in Theorem \ref{thm_rate}. However, the selected locations may not be same over random projections.

Consider the set up  of Theorems \ref{thm_rate0} and \ref{thm_rate}. Let $I^{\xi'}$ be any  interval with width $\xi'$ in $[0,1]$ such that minimum distance $ min_{t,i}|\{|t^*_i-t|:t\in I^{\xi'}\} \succ \xi_n$,  then from the conclusion of Theorem \ref{thm_rate}
\[\frac{1}{n_{pr}}\{\text{ number of change points detected in } I^{\xi'}\}\rightarrow 0 \text{ in probability},  \text{as }n,n_{pr}\uparrow \infty.\]

Similarly, let  $I_c^{\xi'_n}$ be any  interval with width $\xi_n\prec \xi'_n\prec\delta_n $ in $[0,1]$ and $t_i^*\in I_c^{\xi'_n}$ and there is an $\alpha \xi'_n$ radius interval centered around some $t^*_i$ that is contained in   $I_c^{\xi'_n}$, for some $i$ in $1,\dots,l^*$ and $\alpha>0$. Then  \[\frac{1}{n_{pr}}\{\text{ number of change points detected in }I_c^{\xi'_n}\}\rightarrow 1 \text{ in probability},  \text{as }n,n_{pr}\uparrow \infty.\]

Hence, accounting for  the variability over random projection would mean that instead of getting a single location we will get an interval where the change point will be detected over projections with high probability.

\section{Sampling strategy}\label{sec:sampling}
From equation \ref{eq_marg}, a marginal for a change point configuration by integrating out the mean vector can be calculated. We can employ a Metropolis-Hastings algorithm for sampling the change-point configurations. For our sampling, from the current configuration if it includes a change point, we propose {\it death}, {\it move},{\it birth} with  equal probability. In {\it birth} step we select one of the current change point location or equivalently corresponding indicators uniformly from current change points and set it to zero. In move step we randomly select a change point and move it uniformly between preceding and the next change points (for this step we count 0 and 1 as change points in normalized index). For the {\it birth step}, we select a segment randomly induced by current configuration, and propose a change point in that segment using uniform distribution. 
If the current configuration does not contain a change point, then we propose only the {\it birth} step.  Acceptance probabilities can now be calculated from the marginal and prior.

\section{Numerical examples}\label{sec:numerical}

In this section we consider different simulation setups, where the ambient dimension of the observation is $d$. We consider  varying lower dimensional embedding and different level of sparsity of the  signal for large $d$.  We consider two scenarios of both known and unknown covariance structures. In the first example we consider a case of $d=10000$ case where the variances are known. In example 2, we consider  function valued observations drawn from a Gaussian process  observed over a dense grid, where the covariance structure is determined by the underlying Gaussian process covariance kernel. We also perform experiments and report the empirical Hausdorff distance $d_H$ between the true configuration $\{0,t^*_1,\dots,t^*_{l^*},1\}$ and the estimated configuration $\{0,t_1,\dots,t_l,1\}$ over replications.

 \subsection{Example : known variance}
 
In this  example, $100\times 100$ images with total  $d=100,00$ many pixel is considered where the observed image is contaminated with white noise of known variance. The time is normalized between 0 and 1, and the change of image occur at $\lceil 0.3n \rceil,\lceil 0.7n \rceil$-th observations. Here the value of the $l$ th pixel is either a white noise with variance $3$ if the signal is absent, and is $3+\epsilon_i$, where $\epsilon_i\sim N(0,3)$ if the signal  is present.  The errors are independent across pixels and observations. For MCMC sampling, we use 5000 MCMC samples and 2500 burn ins.

\vspace{-.01in}
\begin{figure}[ht!]
\centering
\begin{subfigure}{\textwidth}
\centering
\includegraphics[width=6in,height=3in]{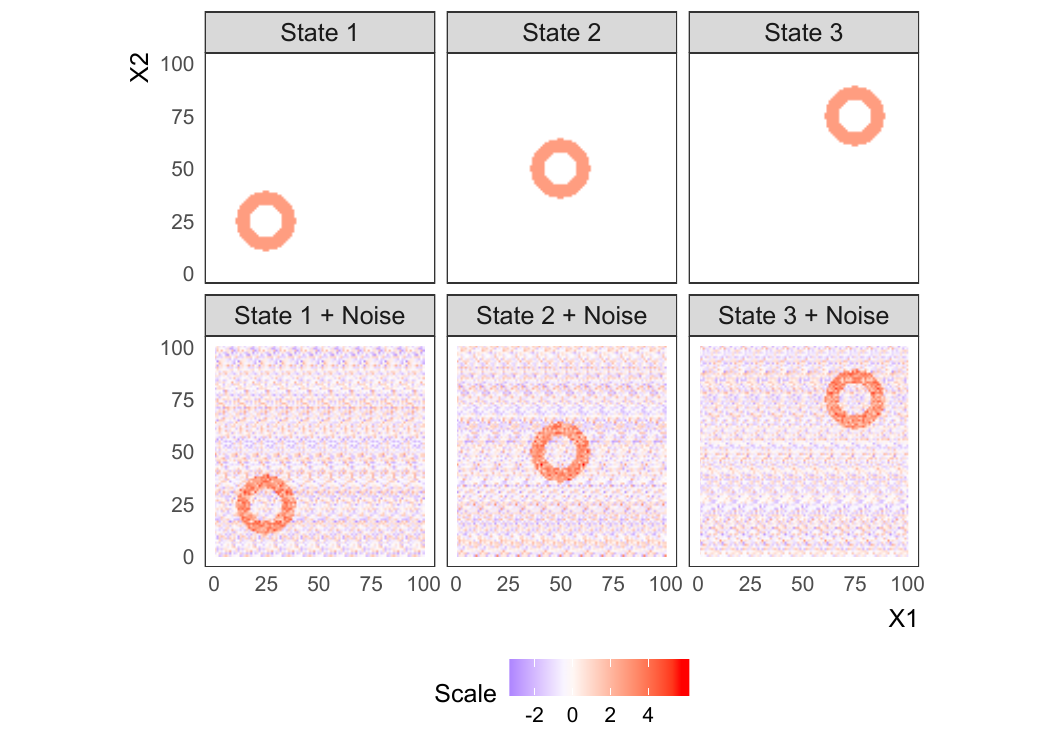}
\label{rp}
\vspace{-.1in}
\caption{Top panel shows time variant mean images. Bottom panel shows noisy image for a typical case for each of the three different correct images. }
\end{subfigure}
\begin{subfigure}{0.8\textwidth}%
\centering
\hspace{-.4in}\includegraphics[height = 1.5in, width=2.4in]{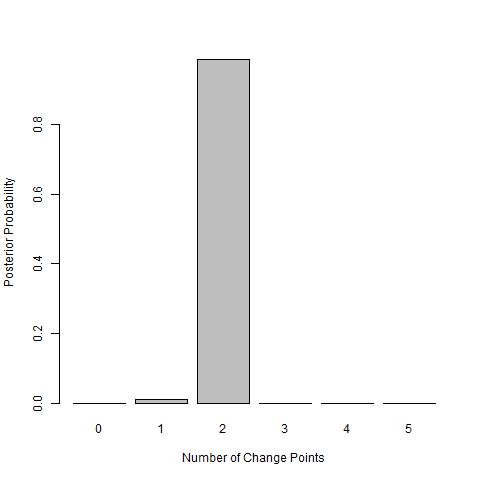}
\includegraphics[height = 1.5in, width=2.4in]{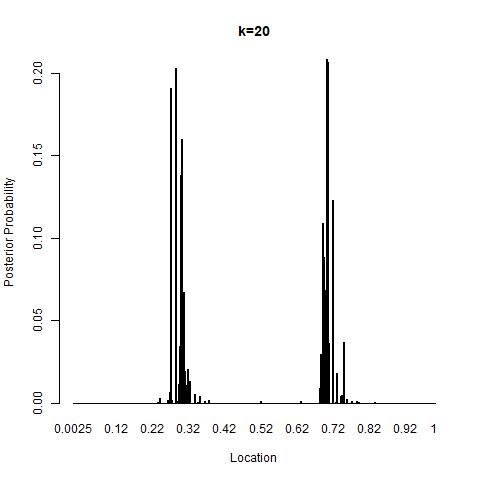}\\
\includegraphics[height = 1.5in, width=2.4in]{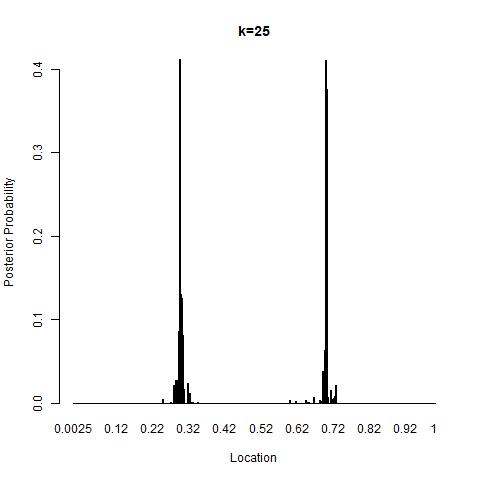}
\includegraphics[height = 1.5in, width=2.4in]{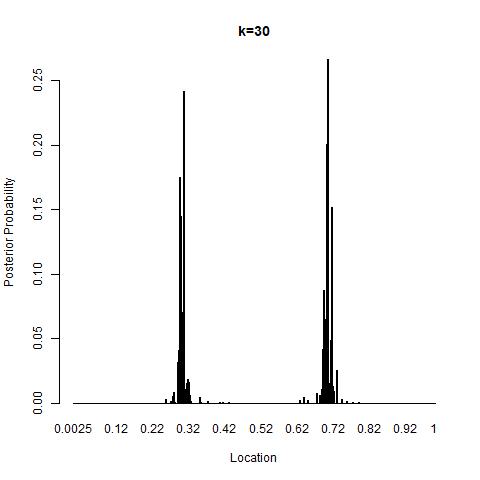}
\caption{Top left panel shows posterior probability of number of change points, averaged over  random projections for $k=20$. Top right panel shows the posterior probability of a location being a change point, averaged over random projections for $k=20$, and bottom panel shows the the posterior probability of a location being a change point for $k=25$ and $30$.}%
\label{lp}%
\end{subfigure}
\caption{Performance of random projection change point detection method for a $100\times100$ image for different  $k$. }
\label{fig:random-proj}
\end{figure}

 Fig. \ref{fig:random-proj} shows  posterior probability of the location $\frac{i}{n}$ being a change point over 50 random projection for various $k$ using $n=400$ observations.  A typical case for $k=20$, that is projecting on to a 20 dimensional space shows more than 98\% of posterior samples detect correct number of change points (two in this case), when averaging over  random projections. Also,  small interval around true change points gets most of the mass in posterior distribution (location 0.3 and 0.7 in normalized index).

\subsection{Example : functional data}

The following example is motivated by  high-frequency observations of functional data that can be seen in econometrics application. In such applications, we can observe functions in dense grid points where $d$, the number of grid points can be high. 
We consider a case of functional data where we have $d=100$ time grids for each realization of the function $X_i(s_j)$, where $s_j\in\{\frac{1}{100},\frac{2}{100},\dots,1\}$, for $i=1,\dots,n$. For this example we assume that the grid points are same across index $i$. 
We consider a case with one change point and a case  with two change points, in settings similar to \citet{BONIECE2025106023}, where we use a KLE type expansion for data generation. The underlying covariance structure is induced by the covariance kernel which is unknown.  

 For the one change point case:   $X_i(s)=\sum_{j=1}^M \lambda_j\eta_{ij}v_j(s)$ ; $\lambda_j=exp(-\frac{j-1}{2})$; $v_j(s)=\sqrt{2}sin(2\pi s)+w_i(s)$; $M=10$ for $i/n\in [0,0.4)$.
 For  $0.4<i/n\leq 1$: $X_i(s)=\phi_1(s)+\sum_{j=1}^M\lambda_j\eta_{ij}v_j(s)+w_i(s)$, where $\phi_1(s)=3\sin(2\pi s)$.  For  $0.8<i/n\leq 1$,  $X_i(s)=\sum_{j=1}^M\lambda_j\eta_{ij}v_j(s)+w_i(s)$, where $\phi_2(s)=-\sin(2\pi s)$.  Here $\eta_{ij}$,'s are independent $N(0,1)$ and $w_i(s_j)$ are random $N(0,\sigma^2)$. 

 For the two change points case:   $X_i(s)=\sum_{j=1}^M \lambda_j\eta_{ij}v_j(s)$ for $i/n\in [0,0.4)$; and 
 for  $0.4<i/n\leq 8$: $X_i(s)=\phi_1(s)+\sum_{j=1}^M\lambda_j\eta_{ij}v_j(s)+w_i(s)$,  and   for  $0.8<i/n\leq 1$,  $X_i(s)=-\phi_1(s)+\sum_{j=1}^M\lambda_j\eta_{ij}v_j(s)+w_i(s)$. 

\begin{figure}[ht!]
\centering
\includegraphics[width=2in,height=2in]{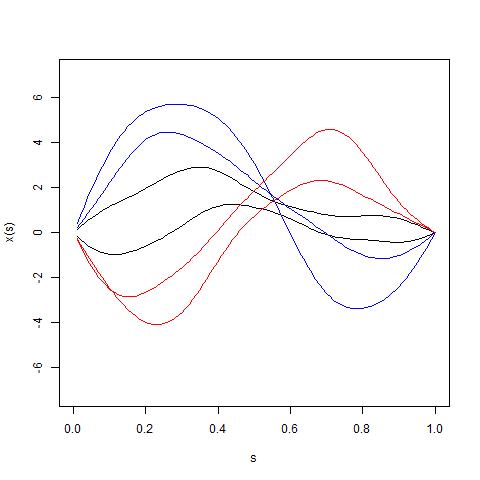}
\includegraphics[width=2in,height=2in]{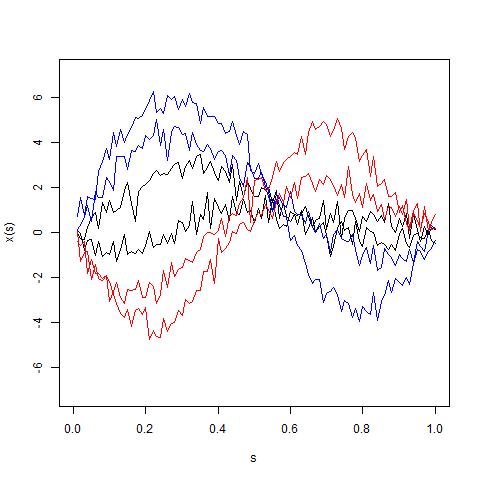}
\includegraphics[width=2in,height=2in]{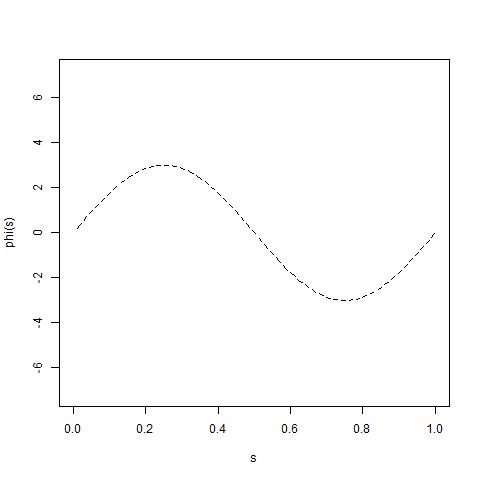}
\\
\includegraphics[width=2in,height=2in]{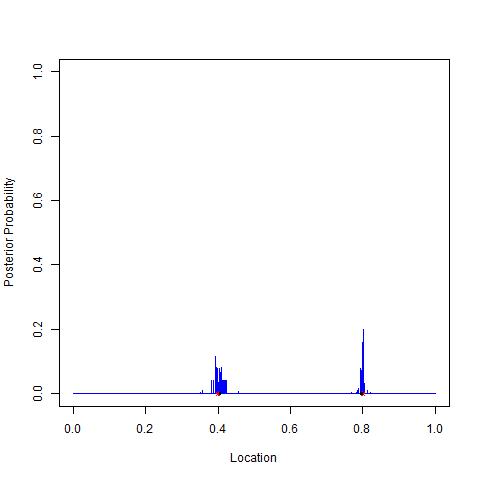}
\includegraphics[width=2in,height=2in]{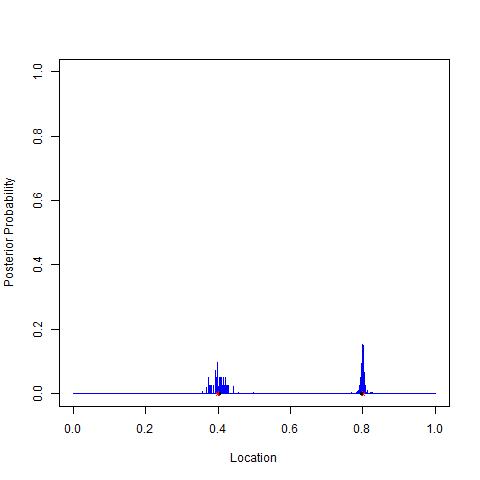}
\includegraphics[width=2in,height=2in]{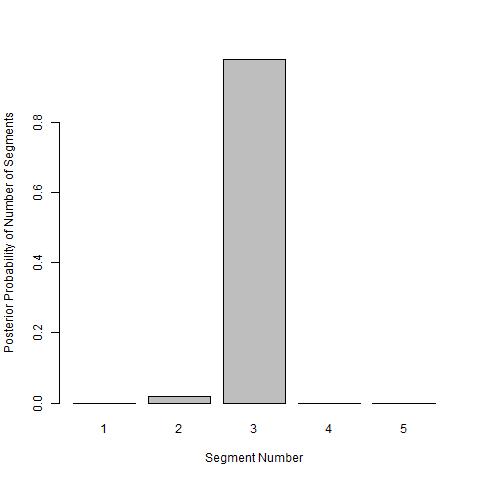}
\caption{Top:-left panel shows random mean functions for $\frac{i}{n}\leq0.4$(black), $0.4< \frac{i}{n}\leq0.8$(blue), and  $\frac{i}{n}>0.8$(red), and top-middle panel shows typical observations in these three segments. Top-right panel shows  mean function shift $\phi_1(s)$ that occurs at  $\frac{i}{n}=0.4$, for Example 2.
Bottom-left panel shows for a case for two change points at $t=0.4$ and $0.8$. Here  $n=800, k_n=10$, and posterior probability of a location being change point is given using 50 random projections  where random projections with higher fit error omitted,  and   true change points are given by red "*".  True and estimated change points almost overlap. Bottom left panel we omit 50\% of projections and  in bottom middle panel we omit 20\% projections based on fitted error. Bottom-right  panel shows probability of number of segments averaged over random projections.}
\label{fn_data}
\end{figure}

 Figure \ref{fn_data} top panel shows random mean functions, observations on the grid points, and a mean shift of $\phi_1(s), s\in[0,1]$ at $\frac{i}{n}=0.4$, and $\sigma=0.5$. Using $k_n=10$, and 50 random projections Figure \ref{fn_data} shows posterior probability that $i$ th observation is a change point. For $k_n=10$ dimensional projection and 50 random projections, the posterior probability of change point locations and the number of segments are shown in bottom panel in Figure \ref{fn_data}. More than 95\% cases give correct number of segment (three).  

We perform a short simulation study with $k_n\sim \log n$, $-\log p_n=k^\alpha_n\log n$, where $\alpha=1.1,1.2$, with 100 replications and 25 projections in each replication. The results are presented in Table \ref{Ex2_sim}, where with increasing $n$ the the Hausdorff distance $d_H$ decreases. The metric $d_H$  computes distance  between true set ( $\{0,.4,1\}$ for one change point case and $\{0,.4,.8,1\}$ for the two change point case), and the estimated set. The dimension is selected by minimizing the mean squared error in the ambient space. As Theorem \ref{emp_main} guarantees   in-probability convergence over random projections, the empirical $d_H$ is calculated here by considering projections where the mean-squared error for the fit (in $d_n$ dimensional space) is less than $90$th empirical quantile. 

 A  simulation is also conducted to show the effect of different $k_n$ for the case with two change points for  when $-\log p_n=k_n^\alpha\log n$, and it is shown  in Table \ref{Ex2_sim}. Small to moderately large $k_n$ performs well but with larger $k_n$ the penalty induced by the prior dominates and the performance deteriorates if $k_n$ is too large. However,  we do not see a strictly  $U$-shaped pattern with increasing $k_n$.

\begin{table}[H]
\centering
  \begin{tabular}{|c|  c c c c  c c|}
  \hline
& \multicolumn{6}{c|}{$d_H$}\\
$\underline{\tau}$ & 
      \multicolumn{2}{c}{$n=800$} &
      \multicolumn{2}{c}{$n=600$} &
      \multicolumn{2}{c|}{$n=400$} \\
&$\alpha=1.1$&$\alpha=1.2$&$\alpha=1.1$&$\alpha=1.2$&$\alpha=1.1$&$\alpha=1.2$\\
 \hline

 $\underline{\tau}=\{0.4\}^{(1)}$&.0036&.0043&.0043&.0054&.0059&.0077\\
 $\underline{\tau}=\{0.4\}^{(2)}$&.0022&.0027&.0028&.0036&.0035&.0047\\
  $\underline{\tau}=\{0.4,0.8\}^{(1)}$&.0165&.0201&.0204&.0198&.0275&.0328\\
  $\underline{\tau}=\{0.4,0.8\}^{(2)}$&.0106&.0109&.0115&.0121&.0148&0169\\

 \hline

  \end{tabular}
   \caption{Example 2. Change point estimation accuracy for different prior choice and $n$. For row marked by $^ {(1)}$, quantities averaged over random projections with projections with top 10\%  fitted error are omitted. For row marked by $^ {(2)}$, quantities are averaged over all random projection. Projection dimension is selected by minimizing the fitted error averaged over projection in each replication. }
 \label{Ex2_sim}
\end{table}

\subsubsection{Comment: selecting embedding dimension} Assumption A3 and R give sufficient conditions for selection $k_n$. In the examples considered, relatively small embedding dimension performs well to detect change points. In the posterior computation, the likelihood part minimizes the loss for the projected data and the prior part induces a penalty on the number of change points, where the penalty increases with dimension. With increasing $k_n$ the pairwise distances are captured, and different segments with changing means can be identified. However, if $k_n$ is too large, the penalty part, induced by the  prior, dominates and change points are not detected.  An ad-hoc estimate for the optimum dimension can be selected by minimizing the mean error square error of the fit (for the estimated change-point configuration),  in the ambient $d_n$ dimensional space. 
\begin{figure}[ht!]
\centering
\includegraphics[width=2in,height=2in]{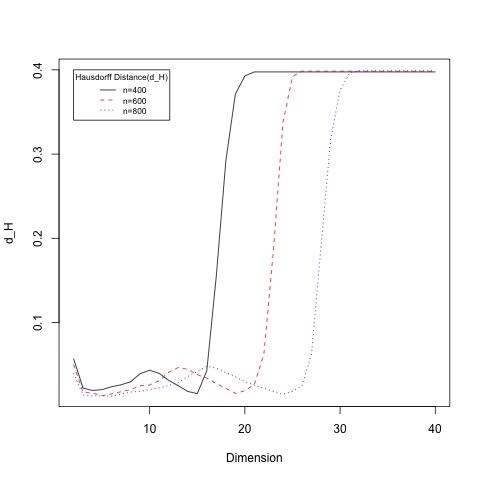}
\includegraphics[width=2in,height=2in]{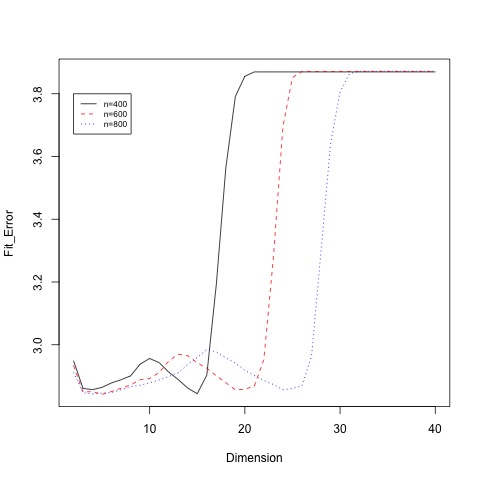}
\caption{Hausdorff distance ($d_H$) vs  dimension ($k_n$) (left panel), and mean fitted error vs dimension, for
 $\tau=\{0.4\}$  $k_n\in\{2,3,4\cdots,40\}$ with $n=400$}
\label{pred_dim}
\end{figure}

\section{Concluding remarks}\label{sec:conclusion}

This work  provides theoretical foundation of change point detection under norm preserving random projection in a Bayesian framework. Consistency is shown under known and unknown covariance structure, and rates of convergence have been shown.  Even with a much smaller embedding dimension the change point is accurately estimated. 

 Change in high dimensional covariance structure (for the $d_n$ dimensional object) along with mean remains an intriguing problem, for cases we want to detect change in pairwise relations.  From the simulation and from the fact the pairwise inner products are preserved it seems the random projection based method should be able to detect such change in covariance structure and should be studied further. 
 
\section{Appendix}

In the following proofs, we use the fact that the maximum of the absolute values of  $n$ mean zero variance one normal greater than $\bar{C}\sqrt{\log n}$ has probability less $n^{-c}$, for any given $c$, if we choose $\bar{C}$ large enough.  Some auxiliary results that are needed for the proofs are presented later. 
\subsection{Proof of Theorem \ref{thm_rate0}}

Note that for $M_{\tilde {\underline{\tau}},l}$,  $E_{1,j}=\sum_{k=1}^{l^*}\sum_{i\in P_j\cap P_k^*}{e_{i}^\phi}'\Sigma_\phi^{-1}({\underline{\theta}^*}^{\phi}_k-E[\underline{\bar{z}}^{(j)}])$;
 $E_{2,j}=\sum_{k=1}^{l^*}\sum_{i\in P_j\cap P_k^*}{{e_{i}^\phi}'}\Sigma_\phi^{-1}(E[\underline{\bar{z}}^{(j)}]-\underline{\bar{z}}^{(j)})$; 
$E_{3,j}=\sum_{k=1}^{l^*}\sum_{i\in P_j\cap P_k^*}({\underline{\theta}^*}^{\phi}_k-E[\underline{\bar{z}}^{(j)}])'\Sigma_\phi^{-1}(E[\underline{\bar{z}}^{(j)}]-\underline{\bar{z}}^{(j)})$.

\underline {\bf Calculation of orders of $E_{1,j}, E_{2,j}, E_{3,j},  S_{2,j},S_{3,j}$ for $M_{\tilde {\underline{\tau}},l}$}

For calculating upper bounds for  $|\sum_jE_{1,j}|, |\sum_jE_{2,j}|, |\sum_jE_{3,j}|$, we consider the case where $\xi_n\succeq \delta_n$({\bf Case 1}) and $\xi_n\prec \delta_n$({\bf Case 2}) separately. It can be seen that for {\bf Cae 2},  $\xi_n\leq \alpha \delta_n$ for any fixed $\alpha>0$ for large $n$.

{\bf Case 1}

First, $ {\underline{e}_i^{\phi,s}}= {{\underline{e}_i^\phi}' \Sigma_\phi^{-1/2}}\sim N(\underline{0},{\bf I}_{k_n})$, and each entry of $({{\underline{\theta}}^*}^{}_k-E[\underline{\bar{y}}^{(j)}])$ is bounded and $\|({\underline{\theta}^*}^{\phi}_k-E[\underline{\bar{z}}^{(j)}])\|_2^2\preceq d_n$; and therefore, $\|\Sigma_\phi^{-1/2}({\underline{\theta}^*}^{\phi}_k-E[\underline{\bar{z}}^{(j)}])\|_2^2\preceq k_n$ with probability $1-\gamma_n$ such that $\gamma_n\rightarrow 0$ (from Proposition \ref{eigen_prop} with high probability bound on the Eigen values of $\Sigma_\phi$).

{\it \underline{Bound for $|\sum_jE_{1,j}|$}}

Let for $i\in P_j$ $\underline{w}_i=\Sigma_\phi^{-1/2}({\underline{\theta}^*}^{\phi}_i-E[\underline{\bar{z}}^{(j)}])$. Then, $\sum_jE_{1,j}=\sum_i\underline{w}'_i {\underline{e}_i^{\phi,s}}$, where $\underline{w}'_i {\underline{e}_i^{\phi,s}}\sim N(0,\|w_i\|^2_2)$ with $ \|w_i\|^2_2\preceq k_n$. Hence, $|\sum_j\sum_jE_{1,j}|\preceq \sqrt{nk_n}\sqrt{\log n}$ in probability.

{\it \underline{Bound for $|\sum_jE_{3,j}|$}}

Next, we note that $\Sigma_\phi^{-\frac{1}{2}}(E[\underline{\bar{z}}^{(j)}]-\underline{\bar{z}}^{(j)})\sim N(\underline{0},{n_j}^{-1}{\bf I}_{k_n})$ and independent over $j$.  Hence, $E_{3,j}=$ $\sum_k n_{j,k}\underline{w}_{j,k}'\Sigma_\phi^{-\frac{1}{2}}(E[\underline{\bar{z}}^{(j)}]-\underline{\bar{z}}^{(j)})$, where $n_{j,k}=\#\{P_j\cap P^*_k\}$, $ \underline{w}'_{j,k}=({\underline{\theta}^*}^{\phi}_k-E[\underline{\bar{z}}^{(j)}])'\Sigma_\phi^{-\frac{1}{2}}$, with $\|\underline{w}_{j,k}\|_2^2\preceq k_n$ and $\sum_k n_{j,k}\underline{w}_{j,k}'\Sigma_\phi^{-\frac{1}{2}}(E[\underline{\bar{z}}^{(j)}]-\underline{\bar{z}}^{(j)})$ follows mean zero normal with variance $\preceq n_j k_n$. Hence, $\sum_j E_{3,j}$ mean zero normal with variance $\preceq nk_n$ and $|\sum_j E_{3,j}|\preceq \sqrt{nk_n}\sqrt{\log n }$ in probability. 

{\it \underline{Bound for $|\sum_jE_{2,j}|$}}

For $E_{2,j}=\sum_{i\in P_j}{{e_{i}^\phi}'}\Sigma_\phi^{-1}(E[\underline{\bar{z}}^{(j)}]-\underline{\bar{z}}^{(j)})=\large(\frac{1}{\sqrt{n_j}}\sum_{i\in P_j}{{e_{i}^\phi}'}\Sigma_\phi^{-\frac{1}{2}}\large)\Sigma_\phi^{-\frac{1}{2}}\sqrt{n_j}(E[\underline{\bar{z}}^{(j)}]-\underline{\bar{z}}^{(j)})$,
 we have in probability, $\| \Sigma_\phi^{-\frac{1}{2}}\sqrt{n_j}(E[\underline{\bar{z}}^{(j)}]-\underline{\bar{z}}^{(j)})\|_\infty\preceq \sqrt{log k_n}\preceq \sqrt{\log n}$ and $\|\Sigma_\phi^{-\frac{1}{2}}\sqrt{n_j}(E[\underline{\bar{z}}^{(j)}]-\underline{\bar{z}}^{(j)})\|_\infty\preceq \sqrt{\log k_n} \preceq\sqrt{ \log  n}$.

Hence, $\| \Sigma_\phi^{-\frac{1}{2}}\sqrt{n_j}(E[\underline{\bar{z}}^{(j)}]-\underline{\bar{z}}^{(j)})\|_2^2 \preceq k_n\log n$ and $\|\Sigma_\phi^{-\frac{1}{2}}\sqrt{n_j}(E[\underline{\bar{z}}^{(j)}]-\underline{\bar{z}}^{(j)})\|_2^2\preceq k_n\log n$, in probability. Therefore, $|\sum_j E_{2,j}|\preceq k_n\log n$, in probability.

{\bf Case 2}

 We note that $l\geq l^*$ for Case 2, as otherwise 
   $d_1(\tilde{\underline{\tau}}^*,\tilde{\underline{\tau}}^{(l)})\prec \delta_n$ not possible. Let $\tilde{P}^*_k$, $k=1,\dots,l+1$ be the partition corresponding to the refinement $\tilde{\underline{\tau}}^{^*,(l)}=\{\tilde{t}^*_1,\dots,\tilde{t}^*_l\}$ such that $d_1(\tilde{\underline{\tau}}^{(*,l)},\tilde{\underline{\tau}}^{(l)})=d_1(\tilde{\underline{\tau}}^*,\tilde{\underline{\tau}}^{(l)})$.  

Next, $\#\{i:i\not \in P_j^*\cap\tilde{P}_j^* \text{ for some }j\}\sim n\xi_n$.
Hence, $i\in P_j^*\cap\tilde{P}_j^*$, $|({{\underline{\theta}}^*}^{}_i-E[\underline{\bar{y}}^{(j)}])|_\infty\preceq\xi_n\delta_n^{-1}$.

We define $n_{j,k}=\#\{i:P_j\cap \tilde{P}_k^*\}$ and $\underline{w}_{j,k}$ be the value of $\underline{w}_i$ in $P_j\cap\tilde{P}^*_k$.

{\it \underline{Bound for $|\sum_jE_{1,j}|$}}

We have, $E_{1,j}^{(1)}=\sum_{i\in P_j\cap\tilde{P}_j^*}\underline{w}'_i {\underline{e}_i^{\phi,s}}$, where $\underline{w}'_i {\underline{e}_i^{\phi,s}}\sim N(0,\|w_i\|^2_2)$ with$ \|w_i\|^2_2\preceq k_n(\frac{\xi_n}{\delta_n})^2$ for $i \in P_j\cap\tilde{P}_j^*$.
Hence, $\sum_jE_{1,j}^{(1)}\sim N(0,v^{(1)}_n)$ with $v^{(1)}_n\preceq n k_n (\frac{\xi_n}{\delta_n})^2$. Hence, $|\sum_jE_{1,j}^{(1)}|\preceq \sqrt{nk_n}\frac{\xi_n}{\delta_n}\sqrt{\log n}$ in probability. 

For $E_{1,j}^{(2)}=\sum_{i\in P_j:i\not\in P_j^*\cap\tilde{P}_j^*}\underline{w}'_i {\underline{e}_i^{\phi,s}}$, where $\underline{w}'_i {\underline{e}_i^{\phi,s}}\sim N(0,\|w_i\|^2_2)$ with$ \|w_i\|^2_2\preceq k_n$. Hence, Hence, $\sum_jE_{1,j}^{(2)}\sim N(0,v^{(2)}_n)$ with $,v^{(2)}_n\preceq  k_nn\xi_n$. Hence, $|\sum_jE_{1,j}^{(2)}|\preceq \sqrt{nk_n\xi_n}\sqrt{\log n}$. 

Hence, 
$|\sum_jE_{1,j}|\preceq \sqrt{nk_n\xi_n}\sqrt{\log n}+ \sqrt{nk_n}\frac{\xi_n}{\delta_n}\sqrt{\log n}$
in probability.

{\it \underline{Bound for $|\sum_jE_{3,j}|$}}

Define, $E_{3,j}^{(1)}=\sum_{i\in P_j\cap \tilde{P}_j^*}\underline{w}_{j,k}'\Sigma_\phi^{-\frac{1}{2}}(E[\underline{\bar{z}}^{(j)}]-\underline{\bar{z}}^{(j)})$ and $E_{3,j}^{(2)}=\sum_{i\in P_j:i\not \in P_j\cap \tilde{P}_j^*}\underline{w}_{j,k}'\Sigma_\phi^{-\frac{1}{2}}(E[\underline{\bar{z}}^{(j)}]-\underline{\bar{z}}^{(j)})$.

$E^{(1)}_{3,j}=\sum_k n_{j,j}\underline{w}_i'\Sigma_\phi^{-\frac{1}{2}}(E[\underline{\bar{z}}^{(j)}]-\underline{\bar{z}}^{(j)})$ and $var(E^{(1)}_{3,j})= n_{jj}^2\|\underline{w}_{j,j}\|^2_2n_j^{-1}\preceq n_j (\frac{\xi_n}{\delta_n})^2k_n$ and $var(\sum_j E^{(1)}_{3,j} )\preceq  n (\frac{\xi_n}{\delta_n})^2k_n$. Hence, $|\sum_j E^{(1)}_{3,j}|\preceq  \sqrt{nk_n}\frac{\xi_n}{\delta_n}\sqrt{\log n}$ in probability.

Now, $E^{(2)}_{3,j}=\sum_{i\in P_j:i\not \in P_j\cap \tilde{P}_j^*}\underline{w}_i'\Sigma_\phi^{-\frac{1}{2}}(E[\underline{\bar{z}}^{(j)}]-\underline{\bar{z}}^{(j)})=\sum_{k\neq j}n_{j,k}\underline{w}_{j,k}'\Sigma_\phi^{-\frac{1}{2}}(E[\underline{\bar{z}}^{(j)}]-\underline{\bar{z}}^{(j)})$.  

As, $n_j\geq n\delta_n$ and $\sum_{j\neq k} n_{j,k}\preceq n\xi_n$, $\|\underline{w}_{j,k}\|^2_2\preceq k_n$,  $var(E^{(2)}_{3,j})\preceq n\xi_n^2k_n\delta_n^{-1}$ and $|\sum_{j}E^{(2)}_{3,j}|\preceq\sqrt{nk_n}\frac{\xi_n}{\sqrt{\delta_n}}\sqrt{\log n}$ in probability.

Hence, \[|\sum_jE_{3,j}|\preceq \sqrt{nk_n}\frac{\xi_n}{{\delta_n}}\sqrt{\log n}\]
in probability.

{\bf Bounds for $\sum_jS_{3,j}$ and $\sum S_{2,j}$}

$S_{3,j}\sim \chi^2_{k_n}$ and hence, $\sum_jS_{3,j}\prec k_n\log n$ in probability. Next, we note that there exists $j',k'$ such that $t_{k'}<t^*_{j'}<t_{k'+1}$ such that $min\{|t^*_j-t_{k'}|,|t^*_j-t_{k'+1}|\geq \xi_n$. Hence, \[S_{2,k}=\sum_{i\in P_{k'
}}({\theta^*}^{\phi}_i-E[\underline{\bar{z}}^{(j)}])'\Sigma_\phi^{-1}({\theta^*}^{\phi}_i-E[\underline{\bar{z}}^{(j)}])\succeq  n \xi_n\Delta_n\frac{k_n}{d_n}\]
for some $k$.

\underline{\bf Calculation for order in $M_{{\underline{\tau}}^*}$  and $M_{\tilde {\underline{\tau}}^*,l}$}

Both for the $M_{{\underline{\tau}}^*}$  and $M_{\tilde {\underline{\tau}}^*,l}$, we have,  $\sum_jS_{3,j} \prec  k_n\log n$ in probability and $E_{1,j}$, and $E_{3,j}$'s are zero and $|\sum_jE_{2,j}|\preceq k_n\log n $.

{\bf Combining the parts}

Hence, for Case 1, and $l\leq l^*$, \[-2\log {P({\bf Z}^\phi_n|M_{{\underline{\tilde{\tau}}},l})}+ 2\log {P({\bf Z}^\phi_n|M_{{\underline{\tau}}^*,l^*})}\succeq n \delta_n\frac{\Delta _n k_n}{d_n}-R_n\rightarrow \infty\] in probability, where 
\[R_n=k_n\log n+\sqrt{nk_n}\sqrt{\log n}.\]

For $l > l^*$ and Case 2,   \[-2\log {P({\bf Z}^\phi_n|M_{{\underline{\tilde{\tau}}},l})}+ 2\log {P({\bf Z}^\phi_n|M_{\underline{\tilde{\tau}}^*,l})}\succeq n \xi_n\frac{\Delta _n k_n}{d_n}-R_n\rightarrow \infty\] in probability, where 
\[R_n=k_n\log n+\sqrt{nk_n\xi_n}\sqrt{\log n}+\sqrt{nk_n}\sqrt{\log n}\frac{\xi_n}{\delta_n}\prec  n \xi_n\frac{\Delta _n k_n}{d_n}
 .\]

Also, \[|2\log {P({\bf Z}^\phi_n|M_{\underline{\tilde{\tau}}^*,l})}-2\log {P({\bf Z}^\phi_n|M_{{\underline{\tau}}^*,l^*})}|\preceq k_n\log n\] Hence,  \[-2\log {P({\bf Z}^\phi_n|M_{{\underline{\tilde{\tau}}},l})}+ 2\log {P({\bf Z}^\phi_n|M_{{\underline{\tau}}^*,l^*})}\succeq n \xi_n\frac{\Delta _n k_n}{d_n}\rightarrow \infty\] in probability.

\subsection{Proof of Theorem \ref{thm_rate}}
For $l<l^*$, we have $d_1( {\underline{\tau}}^*, \tilde{\underline{\tau}}^{(l)})\succeq \delta_n$
\[\log\Pi_\phi(M_{\tilde {\underline{\tau}},l}: M_{ {\underline{\tau}}^*,l^*})\preceq- n\delta_n\Delta_n\frac{k_n}{d_n}+\sqrt{nk_n}\sqrt{\log n}+k_n\log n+l\log p_n\rightarrow -\infty\]
in probability.

For $l\geq l^*$ and $d_1( {\underline{\tau}}^*, \tilde{\underline{\tau}}^{(l)})\sim \tilde{\xi}_n\succeq \xi_n$
\[\log\Pi_\phi(M_{\tilde {\underline{\tau}},l}: M_{ {\underline{\tau}}^*,l^*})\preceq- n\xi_n\Delta_n\frac{k_n}{d_n}+\sqrt{nk_n\xi_n}\sqrt{\log n}+\sqrt{nk_n}\frac{\xi_n}{\delta_n}\sqrt{\log n}+k_n\log n+(l-l^*)\log p_n\rightarrow -\infty\]
in probability.

Next, we cosider the case $l>l^*$ and $d_1( {\underline{\tau}}^*, \tilde{\underline{\tau}}^{(l)})=\tilde{\xi}_n\prec \xi_n$, does not satisfy ${\bf R}$.

 If, ${n\tilde{\xi}_n}\Delta_n\frac{k_n}{d_n}\preceq \sqrt{n\tilde{\xi}_nk_n}\sqrt{\log n}$, $\sqrt{n\tilde{\xi}_n}\preceq \sqrt{\log n} \frac{d_n}{\Delta_n\sqrt{k_n}}$ and $\sqrt{n\tilde{\xi}_nk_n}\sqrt{\log n}\preceq \frac{d_n}{\Delta_n}\log n$.


 Then, we consider the case where 
\[-2\log {P({\bf Z}^\phi_n|M_{{\underline{\tilde{\tau}}},l})}+ 2\log {P({\bf Z}^\phi_n|M_{\underline{\tilde{\tau}}^*,l})}= \tilde{u}_n-\tilde{v}_n\not\rightarrow\infty\]
in some subsequence, where $\tilde{u}_n\succeq n\xi_n\Delta_n\frac{k_n}{d_n}$, $\tilde{v}_n\preceq k_n\log n+ \frac{d_n}{\Delta_n}\log n$. If \[-2\log {P({\bf Z}^\phi_n|M_{{\underline{\tilde{\tau}}},l})}+ 2\log {P({\bf Z}^\phi_n|M_{\underline{\tilde{\tau}}^*,l})}= \tilde{u}_n-\tilde{v}_n\rightarrow\infty,\]
 as  $\Pi_\phi(M_{\underline{\tilde {\tau}}^*,l}: M_{ {\underline{\tau}}^*,l^*})\rightarrow 0$, in probability,  it will imply that $\Pi_\phi(M_{\tilde {\underline{\tau}},l}: M_{ {\underline{\tau}}^*,l^*})\rightarrow 0$ in probability. 
 Hence, we just need to consider the case $\tilde{u}_n\preceq k_n\log n + \frac{d_n}{\Delta_n}\log n$.
Then, $\log \Pi_\phi(M_{\underline{\tilde {\tau}},l}: M_{ {\underline{\tau}}^*,l^*})\preceq k_n\log  n+ \frac{d_n}{\Delta_n}\log n+\log p_n\rightarrow -\infty$, in probability, in that subsequence.

\underline{The case for refinement: $\Pi_\phi(M_{\underline{\tilde {\tau}}^*,l}: M_{ {\underline{\tau}}^*,l^*})\rightarrow 0$}

If  ${\tilde{\underline{\tau}}}^{(*,l)}$ is a refinement of ${{\underline{\tau}}}^{(*,l^*)}={{\underline{\tau}}}^{*}$, then $P^*_j$'s can be written as union of $\tilde{P}^*_{j_1},\dots,\tilde{P}^*_{j_m}$, where $j_1,\dots, j_m\in \{1,\dots,l\}$ and $m<l$. Suppose, $\underline{\tilde{\bar{z}}}^{(j_i)}$ be the average in $P^*_j\cap \tilde{P}_{j_i}^*$ ; $i=1,\dots,m.$

Then,\begin{eqnarray*}
\sum_{i\in P_j^*}(\underline{z}_i-\underline{\bar{z}}^{(j)})'\Sigma_\phi^{-1}(\underline{z}_i-\underline{\bar{z}}^{(j)})&=&\sum_{l=1}^m\sum_{i\in P_j^*\cap \tilde{P}^*_{j_l}}(\underline{z}_i-\underline{\bar{z}}^{(j)})'\Sigma_\phi^{-1}(\underline{z}_i-\underline{\bar{z}}^{(j)})\\
&=&\sum_{l=1}^m\sum_{i\in P_j^*\cap  \tilde{P}^*_{j_l}}\big[(\underline{z}_i-{\underline{\tilde{\bar{z}}}}^{(j_l)})'\Sigma_\phi^{-1}(\underline{z}_i-{\underline{\tilde{\bar{z}}}}^{(j_l)})+(\underline{\bar{z}}^{(j)}-{\underline{\tilde{\bar{z}}}}^{(j_l)})'\Sigma_\phi^{-1}(\underline{\bar{z}}^{(j)}-{\underline{\tilde{\bar{z}}}}^{(j_l)})\big]\\
&=&\sum_{l=1}^m\sum_{i\in P_j^*\cap  \tilde{P}^*_{j_l}}(\underline{z}_i-{\underline{\tilde{\bar{z}}}}^{(j_l)})'\Sigma_\phi^{-1}(\underline{z}_i-{\underline{\tilde{\bar{z}}}}^{(j_l)})+O_p(\chi^2_{k_n}).
\end{eqnarray*}

Hence, follows from condition {\bf P}.

%
\subsection{Empirical estimator}
For a change point configuration given by $\underline{\tau}^{(l)}$, let 
\[\frac{k_n}{d_n} \hat{\Sigma}_{\phi}(\underline{\tau}^{(l)})=\hat{\Sigma}_{\phi,s}=\frac{k_n}{d_n}\frac{1}{n}\sum_{j}\sum_{i\in P_j}(\underline{z}_i-\underline{\bar{z}}^{(j)})(\underline{z}_i-\underline{\bar{z}}^{(j)})'=\sum_{j}\frac{n_j}{n}\hat{\Sigma}_{\phi,s,j}.\]
Here,\[ \hat{\Sigma}_{\phi,s,j}=\frac{k_n}{d_n}\frac{1}{n_j}\sum_{i\in P_j}(\underline{z}_i-\underline{\bar{z}}^{(j)})(\underline{z}_i-\underline{\bar{z}}^{(j)})'=\tilde{\Sigma}^*_{\phi,s,j}+{\Sigma}^{\Delta_n}_{\phi,s,j}+{\Sigma}^{r_n}_{\phi,s,j}+{\Sigma}^{{e_1}}_{\phi,s,j}+{\Sigma}^{{e_2}}_{\phi,s,j}+{\Sigma}^{{e_3}}_{\phi,s,j}\]
where,

\begin{eqnarray*}
\tilde{\Sigma}^*_{\phi,s,j}&=&\frac{k_n}{d_n}\frac{1}{n_j}\sum_{i\in P_j}(\underline{z}_i-\underline{\theta}_i^{*,\phi})(\underline{z}_i-\underline{\theta}_i^{*,\phi})'\\
{\Sigma}^{\Delta_n}_{\phi,s,j}&=&\frac{k_n}{d_n}\frac{1}{n_j}\sum_{i\in P_j}(E[\underline{\bar{z}}^{(j)}]-\underline{\theta}_i^{*,\phi})(E[\underline{\bar{z}}^{(j)]}-\underline{\theta}_i^{*,\phi})'\\
{\Sigma}^{r_n}_{\phi,s,j}&=&\frac{k_n}{d_n}(E[\underline{\bar{z}}^{(j)}]-\underline{\bar{z}}^{(j)})(E[\underline{\bar{z}}^{(j)]}-\underline{\bar{z}}^{(j)})'
\end{eqnarray*}
and ${\Sigma}^{{e_1}}_{\phi,s,j},{\Sigma}^{{e_2}}_{\phi,s,j},{\Sigma}^{{e_3}}_{\phi,s,j}$ are symmetric matrices constructed by the cross-product terms corresponding to error ($e_i^\phi$'s) and mean errors ($(E[\underline{\bar{z}}^{(j)]}-\underline{\bar{z}}^{(j)})$'s) ,  error and biases, and,  biases and mean errors, respectively.  
Let $ \hat{\Sigma}^*_{\phi}=\hat{\Sigma}_{\phi}(\underline{\tau}^*)$, and we write $\tilde{\Sigma}^*_{\phi}= \hat{\Sigma}^*_{\phi}+\Sigma_\phi^o$. Here $ \tilde{\Sigma}^*_{\phi}$ is constructed by replacing the sample mean by the true mean in each segment in $ \hat{\Sigma}^*_{\phi}$.

\underline{\bf Order of ${\Sigma}^{\Delta_n}_{\phi,s,j}$} It can be seen that ${\Sigma}^{\Delta_n}_{\phi,s,j}$ is n.n.d matrix with one eigen value at least of the order of $\frac{k_nn\epsilon_n\Delta_n}{n_jd_n}$ for some $j$, with probability approaching 1, as there are some $j',j$, such that $t_j<t^*_{j'}<t_{j+1}$, and hence, for $i \in P^*_{j'}\cap P_{j+1}$, or in $i \in P^*_{j'+1}\cap P_{j+1}$, $\|(E[\underline{\bar{z}}^{(j)}]-\underline{\theta}_i^{*,\phi})\|^2\sim \Delta_n$ as the pairwise distance is preserved upto $\epsilon$ factor with probability approaching 1, for any two true partitions. 

\underline{\bf Order of ${\Sigma}^{r_n}_{\phi,s,j}$} From the fact that the eigen values of the covariance matrix of $\underline{z}_i$ 's are of the order $\frac{d_n}{k_n}$, we have $P(\|\sqrt{\frac{k_n}{d_n}}(E[\underline{\bar{z}}^{(j)}]-\underline{\bar{z}}^{(j)} )\|_\infty \geq c_0\sqrt{\frac{\log k_n}{n_j}})\leq k_n^{-c_0'}$, $c_0'>0$, choosing $c_0$ large enough. Hence,  the entries of ${\Sigma}^{r_n}_{\phi,s,j}$ are $\preceq \frac{\log k_n}{n_j}$  outside a  set of probability $\gamma_n\rightarrow 0$. 

\underline{\bf Orders of $ {\Sigma}^{{e_1}}_{\phi,s,j},{\Sigma}^{{e_2}}_{\phi,s,j},{\Sigma}^{{e_3}}_{\phi,s,j}$} 

 Similarly, the absolute values of the entries of ${\Sigma}^{{e_2}}_{\phi,s,j}$'s are  $\preceq \sqrt{\frac{k_n}{d_n}}\sqrt{d_n}\frac{\sqrt{\log n}}{\sqrt{n_j}}$ outside a set of probability approaching zero.  This follows writing $\frac{k_n}{d_n}\frac{1}{n_j}\sum_{i\in P_j}(E[\underline{\bar{z}}^{(j)}]-\underline{\theta}_i^{*,\phi}){e_i^\phi}'=\sqrt{\frac{k_n}{d_n}}\sqrt{\frac{1}{n_j}}\Large(\sqrt{\frac{1}{n_j}}\sum_{i\in P_j}(E[\underline{\bar{z}}^{(j)}]-\underline{\theta}_i^{*,\phi})\sqrt{\frac{k_n}{d_n}}{e_i^\phi}'\Large)$ and noting $\|(E[\underline{\bar{z}}^{(j)}]-\underline{\theta}_i^{*,\phi})\|_2^2\preceq d_n$, with probability approaching 1 as $\|(E[\underline{\bar{y}}^{(j)}]-\underline{\theta}_i^{*})\|_2^2\preceq d_n$, and therefore $\| (E[\underline{\bar{z}}^{(j)}]-\underline{\theta}_i^{*,\phi})\|_\infty\preceq\sqrt{d_n}$.  Hence the result follows as $k_n\prec n$.
 
Similarly, the absolute values of the entries of ${\Sigma}^{{e_3}}_{\phi,s,j}$'s are $\preceq \sqrt{\frac{k_n}{d_n}}\sqrt{d_n}\frac{\sqrt{\log k_n}}{\sqrt{n_j}}$, and the absolute values of the entries of ${\Sigma}^{{e_1}}_{\phi,s,j}$'s are $\preceq \log n/n_j$, with probability approaching 1.

 Now, we can prove the main Theorems.

  \subsubsection{Unknown $\Sigma$: Proofs for Theorems \ref{emp_bf} and \ref{emp_main}  }

We reduce Theorems \ref{emp_bf} and \ref{emp_main} the Bayes factors into the Bayes factors for Theorems \ref{thm_rate0} and \ref{thm_rate} plus smaller order terms. Hence, the result will follow from Theorems \ref{thm_rate0} and \ref{thm_rate}.
 
If $\underline{\tau}^{(l)}$ is not a refinement of true configuration $\underline{\tau}^{*}$, we write 
\[
-\log \det(\hat{\Sigma}^{*}_{\phi}) + \log \det\bigl(\hat{\Sigma}_{\phi}(\underline{\tau}^{(l)})\bigr)
= \log \det\Bigl(\mathbf{I} + \hat{\Sigma}_{\phi}^{*\,-\frac{1}{2}}
  \bigl(\hat{\Sigma}_{\phi}(\underline{\tau}^{(l)}) - \hat{\Sigma}^{*}_{\phi}\bigr)
  \hat{\Sigma}_{\phi}^{*\,-\frac{1}{2}}\Bigr)
= \log \det(\mathbf{I} + U).
\]

Then 
\begin{eqnarray}
\log det({\bf I}+U)=\log det({\bf I}+U_1)+\log det({\bf I}+W^{-\frac{1}{2}}\Sigma_\phi^{\Delta_n} W^{-\frac{1}{2}})
\label{log-det1}
\end{eqnarray}
 where $W=({\bf I}+U_1)$, $\frac{k_n}{d_n}\Sigma_\phi^{\Delta_n}=\sum_j\frac{n_j}{n}\Sigma_{\phi,s,j}^{\Delta_n}$. The terms  $\Sigma_{\phi,s,j}^{\Delta_n}$ are defined in Section 9.3 and $\log det({\bf I}+W^{-\frac{1}{2}}\Sigma_\phi^{\Delta_n} W^{-\frac{1}{2}})\succeq\max\{1,\frac{k_n}{d_n}\Delta_n\xi_n\}$.
The following argument will guarantee that the eigen values of $W$ are positive and $W^{-\frac{1}{2}}$ is well defined, and the eigen values are bounded away from zero and infinity with high probability.

Next, for eigen values of $ U_1$,  given by $\lambda_1,\dots,\lambda_{k_n}$, we have $\log  det({\bf I}+U_1)=\sum_j\log(1+\lambda_j)$.
Next, we find an upper bound $u_n$ such that $\sum_j \lambda_j^2=o(u_n)\prec 1$ and $|\sum_j\lambda_j|\preceq u_n$. Hence, it is enough to look at $|\sum_j\lambda_j|=|Tr(U_1)|=|Tr(U_0)+Tr(U_r)|$. 
where $U_0={\Sigma^*_\phi}^{-1}(\Sigma_\phi^{e_1}+\Sigma_\phi^{e_2}+\Sigma_\phi^{e_3}+\Sigma_\phi^{r_n}+\Sigma_\phi^{o})$
and $U_r=(-{(\Sigma^{*}_\phi)^{-1}}+{(\hat{\Sigma}^{*}_\phi)^{-1}})(\Sigma_\phi^{e_1}+\Sigma_\phi^{e_2}+\Sigma_\phi^{e_3}+\Sigma_\phi^{r_n}+\Sigma_\phi^{o})$. 
Here $\frac{k_n}{d_n}\Sigma_\phi^{e_1}=\Sigma_{\phi,s}^{e_1}$, and $\Sigma_{\phi,s}^{e_1}=\sum_j\frac{n_j}{n}\Sigma_{\phi,s,j}^{e_1}$, where $\Sigma_{\phi,s,j}^{e_1}$'s are defined in Section 7.3. The terms $\Sigma_\phi^{e_2},\Sigma_\phi^{e_3}, \Sigma_\phi^{r_n}$ are defined similarly, and $\Sigma_\phi^{o}$ is defined in 8.3. We then show  $|Tr(U_r)|=o(Tr(U_1))$. First, we note that following the order calculations of $E_{1,j},E_{2,j},E_{3,j}, S_{3,j}$, in Theorem \ref{thm_rate0} proof,
  \begin{eqnarray}
|Tr(U_0)|\preceq n^{-1}(\sqrt{n\xi_n}\sqrt{\log n}\sqrt{k_n}+\sqrt{n}\frac{\xi_n}{\delta_n}\sqrt{\log n}\sqrt{k_n}+k_n\log _n)=u_n
\label{trace-decomp1}
\end{eqnarray}

Next,  the Eigen values of $\frac{d_n}{k_n}(-\Sigma_\phi^{*,-1}+\hat{\Sigma}_\phi^{*,-1})$ are real and their absolute values are $\preceq k_n\frac{\sqrt{\log n}}{\sqrt{n}}$. (Follows from equation \eqref{inv_decomp} from the derivation of bounds for $\frac{d_n}{k_n}(-{\Sigma_\phi}^{*,-1}+{\hat{\Sigma}_\phi}^{*,-1})$.) We have 
$
|Tr(U_0)|\preceq n^{-1}(\sqrt{n\xi_n}\sqrt{\log n}\sqrt{k_n}+\sqrt{n}\frac{\xi_n}{\delta_n}\sqrt{\log n}\sqrt{k_n}+k_n\log _n)=u_n
$
 and hence, from the calculation given below we show that $|Tr(U_r)|\preceq c_nk_n\frac{\sqrt{\log n}}{\sqrt{n}}n^{-1}(\sqrt{n\xi_n}\sqrt{k_n}\sqrt{\log n}+\sqrt{n}\frac{\xi_n}{\delta_n}\sqrt{\log n}\sqrt{k_n}+k_n\log _n)=o|Tr(U_1)|$, for any $c_n\succ 1$. Note that for for $\xi_n\succeq \delta_n$ replacing $\frac{\xi_n}{\delta_n},\xi_n$ by 1 provides the upper bound $u_n$.

\underline{$Tr(U_r)$ calculation}: 
Note that from \ref{decomp} replacing the matrix $\Sigma_\phi^{*,-1}$ by $(-\Sigma_\phi^{*,-1}+\hat{\Sigma}_\phi^{*,-1})$, we have $tr(U_r)=n^{-1}\sum_jS^{(r)}_{3j}+E^{(r)}_{1j}+E^{(r)}_{2j}+E^{(r)}_{3j}$ where $S_{3j}^{(r)},E_{1j}^{(r)},E_{2j}^{(r)},E_{3j}^{(r)}$ are analogous to $S_{3j},E_{1j},E_{2j},E_{3j}$ with  $ \Sigma_\phi^{*,-1}$  replaced by $(-\Sigma_\phi^{*,-1}+\hat{\Sigma}_\phi^{*,-1})$ in the quadratic forms.  Thus, $S^{(r)}_{3j}=\sum_{i\in P_j}(E[\underline{\bar{z}}^{(j)}]-\underline{\bar{z}}^{(j)})'\Sigma_\phi^{-\frac{1}{2}} \Large(\Sigma_\phi^{\frac{1}{2}}(-\Sigma_\phi^{*,-1}+\hat{\Sigma}_\phi^{*,-1})\Sigma_\phi^{\frac{1}{2}}\Large)\Sigma_\phi^{-\frac{1}{2}}(E[\underline{\bar{z}}^{(j)}]-\underline{\bar{z}}^{(j)})$. The terms $E_{1j}^{(r)},E_{2j}^{(r)},E_{3j}^{(r)}$ are defined similarly.

Then, for any $k_n\times 1$ vector $\underline{u}$, we note that  $\|{\Sigma_\phi}^{*,\frac{1}{2}}(-{\Sigma_\phi}^{*,-1}+{\hat{\Sigma}_\phi}^{*,-1}){\Sigma_\phi}^{*,\frac{1}{2}}\underline{u}\|_2^2\prec\|\underline{u}\|_2^2k^2_nc_n{\frac{\log n}{n}}$, for any $c_n\succ 1$. Hence, the order of $Tr(U_r)$ calculation follows similar to the order calculation of  $S_{3j},E_{1j},E_{2j},E_{3j}$ with an extra $k_n\sqrt{\frac{\log n}{n}}$ term  multiplied.

\underline{Bound for order of $\sum_j \lambda_j^2$}\\
Each entries of $\frac{k_n}{d_n}(\Sigma_\phi^{e_1}+\Sigma_\phi^{e_2}+\Sigma_\phi^{e_3}+\Sigma_\phi^{o})$ are bounded by a constant multiple of $n^{-1}(\sqrt{n\xi_n}\sqrt{\log n}\sqrt{k_n}+\sqrt{n}\frac{\xi_n}{\delta_n}\sqrt{\log n}\sqrt{k_n}+k_n\log _n)$ with probability approaching one.  Also, the eigen values of $\frac{k_n}{d_n}{\hat{\Sigma}^*_\phi}$ are bounded away from zero and infinity. (proven later)

Hence, we can bound the absolute value of the eigen values of $U_1$ by $k_nn^{-1}(\sqrt{n\xi_n}\sqrt{\log n}\sqrt{k_n}+\sqrt{n}\frac{\xi_n}{\delta_n}\sqrt{\log n}\sqrt{k_n}+k_n\log _n)$.
Hence, for $\xi_n\preceq \delta_n$,  by R:2,  \[n^2\sum_j\lambda_j^2 \preceq  k_n k_n^3(n\xi_n+k_n\log n+n\frac{\xi^2_n}{\delta_n^2}) {\log n}\prec n\sqrt{k_n}\sqrt{n\xi_n}\sqrt{\log n}+nk_n\log n+n\sqrt{n}\sqrt{k_n}\frac{\xi_n}{\delta_n}\sqrt{\log n}\preceq n^2u_n.\]

\underline{Combining the parts}

First we note that $|\log(det \hat{ \Sigma}_{\phi}(\underline{\tau}^{(l)}))|\preceq k_n\log n$. 
In equation \ref{emp_marg_diff}, we can consider $-n\log det  (\widehat{\Sigma_\phi}({\underline{\tau}^*}^{(l^*)}))+n\log det  (\widehat{\Sigma_\phi}(\underline{\tau}^{(l)}))$. Hence, similar to
 Theorem \ref{thm_rate0} proof, if $\xi_n$ satisfies {\bf R} the result follows for Theorem \ref{emp_bf}, as  $-n\log det  (\widehat{\Sigma_\phi}({\underline{\tau}^*}^{(l^*)}))+n\log det  (\widehat{\Sigma_\phi}(\underline{\tau}^{(l)}))\succeq n\frac{k_n}{d_n}\Delta_n\xi_n-nu_n\rightarrow \infty$ in probability, from calculations following equations \ref{log-det1} and \ref{trace-decomp1}.

Next, we note that for a refinement of true configuration, $\underline{\tau}^{*}$,we have $\hat{ \Sigma}_{\phi,s}(\underline{\tau}^{*})=\hat{ \Sigma}_{\phi,s}(\underline{\tau}^{(l)})+\Sigma_s^{r}$, where $\Sigma_s^{r}=\frac{1}{n}\frac{k_n}{d_n}\sum_j\sum_l\sum_{i\in P^*_j\cap P^*_{j_l}}(\underline{\bar{z}}^{(j)}-{\underline{\tilde{\bar{z}}}}^{(j_l)})(\underline{\bar{z}}^{(j)}-{\underline{\tilde{\bar{z}}}}^{(j_l)})'$
 is n.n.d. with entries $\preceq \frac{\log n}{n}$. Writing $A=\hat{ \Sigma}_{\phi,s}(\underline{\tau}^{*})$, and $B=\Sigma^r_s$, we have $|\log(det \hat{ \Sigma}_{\phi}(\underline{\tau}^{(l)}))-\log(det \hat{ \Sigma}_{\phi}(\underline{\tau}^{*}))|\preceq Tr(A^{-1}B)\leq|Tr(\Sigma^{^*,-1}_{\phi,s} B)|+|Tr((A^{-1}-\Sigma^{^*,-1}_{\phi,s})B)|\preceq \frac{k_n \log n}{n}$ in probability. The order of the first part follows from writing $ Tr(\Sigma^{^*,-1}_\phi(\underline{\bar{z}}^{(j)}-{\underline{\tilde{\bar{z}}}}^{(j_l)})(\underline{\bar{z}}^{(j)}-{\underline{\tilde{\bar{z}}}}^{(j_l)})')=(\underline{\bar{z}}^{(j)}-{\underline{\tilde{\bar{z}}}}^{(j_l)})'\Sigma^{^*,-1}_\phi(\underline{\bar{z}}^{(j)}-{\underline{\tilde{\bar{z}}}}^{(j_l)})$, and the order of $|Tr((A^{-1}-\Sigma^{^*,-1}_\phi)B)|$ follows calculation similar to $Tr(U_r)$ calculation.

\subsection*{Auxiliary Results}
\underline{Perturbation bound for $\frac{d_n}{k_n}(-{\Sigma_\phi}^{*,-1}+{\hat{\Sigma}_\phi}^{*,-1})$}

For a $k_n\times k_n$ symmetric positive definite matrix where eigen values are bounded away from zero and infinity, $V$ and its perturbation $\tilde{V}$ such $V+V_\delta=\tilde{V}$ (both depends on $n$), where the entries of $V_\delta$  is bounded by a constant multiple of $\sqrt{\frac{\log n}{n}}\rightarrow 0$ as $n$ goes to infinity. Here, $\frac{k_n}{d_n}\Sigma^*_\phi={V},\frac{k_n}{d_n}\hat{\Sigma}^*_\phi=\tilde{V}$.
\begin{eqnarray}
\tilde{V}^{-1}=V^{-\frac{1}{2}}({\bf I}+V^{-\frac{1}{2}}V_\delta V^{-\frac{1}{2}})^{-1}V^{-\frac{1}{2}}=(V^{-1}-V^{-1}V_\delta V^{-1})+V_r
\label{inv_decomp}
\end{eqnarray}
where absolute values of the entries of $V_r$  is of smaller order than the absolute values of the entries of $V^{-1}V_\delta V^{-1}$. (This step follows from the expansion $(I+A)^{-1}=(I-A-A^2-A^3-\cdots)$.)

\subsection{Proof of Proposition \ref{eigen_prop}} 

Let $\underline{u}$ be unit norm vector of length $k_n$. Note that from \cite{rudelson2010non} on the largest and smallest eigenvalues of the rectangular matrix with mean zero independent sub-gaussian entries,  and from the fact $k_n/d_n\rightarrow 0$,  $P(c_1'd_n<\|A\underline{u}\|_2^2<c_2'd_n)\geq 1-e^{-c_0d_n}$ where $c_0,c_1',c_2'$ are positive constants. Hence,  $P(c_1d_n<\underline{u}'A\Sigma A'\underline{u}<c_2d_n)\geq 1-e^{-c_0d_n}$, where $c_1=\lambda_{d_n}(\Sigma)c_1'$ and $c_2=\lambda_1(\Sigma)c_2'$ where $\lambda_1(\Sigma)\geq \lambda_2(\Sigma)\geq\cdots\geq \lambda_{d_n}(\Sigma)$ are the Eigen values of  $\Sigma$, and the result follows.

\subsection{Proof of Proposition \ref{emp_error_eq}}

Let $v^i_l$ be the $l$ th element of the vector $\sqrt{\frac{k_n}{d_n}}e_i^\phi$, $v^i_{lk}=v^i_lv^i_k$. Note that $E[e^{\lambda v_l}]\leq e^{\sigma^2\lambda^2/2}$ for a fixed $\sigma$ and $E[e^{\lambda(v^i_{lk}-E[v^i_{lk}])}]\leq e^{\nu^2\lambda^2/2}$ for $|\lambda|<1/b$ as product of two sub-gaussian random variables is sub-exponential. 

Note that $ E[\hat{\Sigma}^*_{\phi,s}]=\frac{k_n}{d_n}\Sigma_\phi$. Hence, \[E[\|\widehat{\Sigma}^{*}_{\phi,s}-E[\hat{\Sigma}^*_{\phi,s}]\|_\infty>\epsilon_n)\leq k_n^2e^{-nc'\epsilon_n^2}\leq e^{-nc^*\epsilon_n^2}, 0<c^*<c'\text{ constants.}\]

\subsubsection{Results regarding eigen values of $\hat{\Sigma}^*_{\phi,s}$, $\tilde{\Sigma}^*_{\phi,s}$\newline}
We show that the eigenvalues of $\hat{\Sigma}^*_{\phi,s}$ are between $c_1/2$ and $2c_2$, with high probability, where eigen values of $\Sigma_\phi$ are between $c_1d_n/k_n$ and $c_2d_n/k_n$. For a norm one vector $\underline{u}$,  write $\underline{u}'\hat{\Sigma}^*_{\phi,s}\underline{u}=\underline{u}'{\Sigma}_{\phi,s}\underline{u}+\underline{u}'{\Sigma}^*_{\phi,r_1,s}\underline{u}+\underline{u}'\tilde{\Sigma}^*_{\phi,r_2,s}\underline{u}$, where ${\Sigma}_{\phi,r_1,s}=\hat{\Sigma}^*_{\phi,s}-\tilde{\Sigma}^*_{\phi,s}$, ${\Sigma}_{\phi,r_2,s}=\tilde{\Sigma}^*_{\phi,s}-{\Sigma}_{\phi,s}$. We note that the maximum and minimum value of the quadratic forms are the maximum and minimum eigen values. Hence,  choosing $\epsilon_n$ small enough, with probability $1-\tilde{\gamma}_n$, where $\tilde{\gamma}_n= e^{-nc^*\epsilon_n^2}+e^{-c_0d_n}\rightarrow 0$ (from Propositions \ref{eigen_prop},\ref{emp_error_eq} conclusions), the result holds as $k_n\sqrt{\frac{\log n}{n}}\rightarrow 0$.

 \subsection{Calculation for prior on $\Sigma^{-1}_\phi$}
 We show for the change point combination $\underline{\tau}^{(l)}$ and $\Pi(\Sigma^{-1}_\phi)\propto 1$.
Integrating over the mean vectors,
\[ {P({\bf Z}^\phi_n|M_{{\underline{\tau}},l},\Sigma^{-1}_\phi)}\propto \frac{1}{{\Large(\sqrt{det(\Sigma_\phi)}\Large)}^{(n+k_n-l-1-k_n)}}e^{-\frac{n}{2}tr({\Sigma_\phi}^{-1}\widehat{\Sigma_\phi}(\underline{\tau}^{(l)}))}\prod_j(\frac{1}{\sqrt{n_j}})^{k_n} \] and 
therefore integrating again with respect to $\Sigma^{-1}_\phi$, we have,
\[{P({\bf Z}^\phi_n|M_{{\underline{\tau}},l})}= \frac{1}{{\Large(\sqrt{det(\widehat{\Sigma_\phi}(\underline{\tau}^{(l)}))}\Large)}^{(n-l+k_n)}}\tilde{c}_n\tilde{r}_n \Gamma_{k_n}(\frac{n+k_n-l}{2})\prod_j(\frac{1}{\sqrt{n_j}})^{k_n}\]
where $\tilde{c}_n$ depends on only $n,k_n$, $|\log \tilde{r}_n|\preceq k_n\log n$, and $ \Gamma_{k_n}(\cdot)$ is multivariate Gamma function.

 We note that $\frac{\Gamma(x+0.5)}{\Gamma(x)}\sim\frac{1}{\sqrt{x}}$ for large $x$.
Hence, \[-2\log {P({\bf Z}^\phi_n|M_{{\underline{\tau}},l},\Sigma^\phi)}= ({n}+k_n-l)\log det (\widehat{\Sigma_\phi}(\underline{\tau}^{(l)}))+R'_n(\widehat{\Sigma_\phi}(\underline{\tau}^{(l)}))\]
where $|R'_n(\widehat{\Sigma_\phi}(\underline{\tau}^{(l)}))|\preceq k_n\log n$ uniformly over change-point location with probability $1-\gamma_n$, $\gamma_n\rightarrow 0$. 

\section*{Acknowledgment}

Part of this work was supported by NSF-DMS 2015460.
\bibliographystyle{abbrvnat}

\bibliography{changepoint_refs}
\end{document}